\pdfoutput=1
\documentclass[11pt]{amsart}

\usepackage[margin=1in]{geometry}
\usepackage{amsmath,amssymb,amsthm,mathrsfs}
\usepackage{graphicx,booktabs,tabularx}
\usepackage{xcolor}
\usepackage{tikz}
\usetikzlibrary{positioning,arrows.meta,calc}
\usepackage{accents}
\definecolor{linkblue}{RGB}{0,0,128}
\usepackage[colorlinks=true,linkcolor=linkblue,citecolor=linkblue,urlcolor=linkblue]{hyperref}
\hypersetup{pdftitle={The unified adjoint structure: from symplectic geometry to mean field games and economics},
  pdfauthor={Melvin Leok, Thomas J. Sargent, and Brian K. Tran}}
\usepackage{microtype}

\newtheorem{theorem}{Theorem}
\newtheorem{proposition}[theorem]{Proposition}
\newtheorem{corollary}[theorem]{Corollary}

\newcommand{\R}{\mathbb{R}}
\newcommand{\E}{\mathbb{E}}
\newcommand{\inner}[2]{\left\langle #1, #2 \right\rangle}
\newcommand{\dt}{\partial_t}
\newcommand{\grad}{\nabla}
\newcommand{\diver}{\nabla \cdot}
\newcommand{\Lap}{\Delta}
\newcommand{\Tan}{T}
\newcommand{\Cot}{T^{*}}
\newcommand{\mA}{\mathsf{A}}
\newcommand{\J}{\mathbb{J}}

\newcommand{\cM}{\mathcal{M}}

\DeclareMathOperator{\tr}{tr}

\DeclareMathOperator{\Ric}{Ric}

\renewcommand*{\dot}[1]{%
  \accentset{\mbox{\large\bfseries .}}{#1}}
\renewcommand*{\ddot}[1]{%
  \accentset{\mbox{\large\bfseries .\hspace{-0.25ex}.}}{#1}}

\newcommand{\addtabletext}[1]{\par\smallskip\parbox{\linewidth}{\footnotesize #1}}
\makeatletter
\renewcommand{\paragraph}{\@startsection{paragraph}{4}{\z@}{.5\linespacing\@plus.7\linespacing}{-.5em}{\normalfont\itshape}}
\makeatother

\begin{document}

\title[The unified adjoint structure]{The unified adjoint structure: from symplectic geometry to mean field games and economics}

\author[M. Leok]{Melvin Leok}
\address{Department of Mathematics, University of California San Diego, La Jolla, CA 92093}
\email{mleok@ucsd.edu}

\author[T. J. Sargent]{Thomas J. Sargent}
\address{Department of Economics, New York University, New York, NY 10012}
\email{thomas.sargent@nyu.edu}

\author[B. K. Tran]{Brian K. Tran}
\address{Department of Mathematics and Statistics, California State University, Long Beach, Long Beach, CA 90840}
\email{brian.tran@csulb.edu}


\begin{abstract}
Adjoint equations connect dynamics, control, and economics by pairing a quantity that evolves forward with one that evolves backward: a state with its costate, a density with an observable, a plan with its shadow price. Lifting forward dynamics to the cotangent bundle makes the backward equation the adjoint of the linearized flow and conserves the pairing of costates and state variations. We develop this structure from mechanics, through the maximum principle and transport, to mean field games (MFGs), and to adjoint-structure-preserving discretizations. This structure is realized in several economic applications, which differ in how the costate is set. In MFGs, the Fokker--Planck equation is the formal adjoint of the frozen-policy transport part of the linearized Hamilton--Jacobi--Bellman equation, and potential couplings give a variational system with Noether conservation laws. In a linear-quadratic MFG, equilibrium closes on the mean state and marginal cost, and, as is known without drift spillovers, reciprocal interactions make the aggregate generator Hamiltonian after a scalar shift. A scalar drift spillover preserves this Hamiltonian structure but moves the center of the spectral pairing off the discount threshold, so infinite-horizon equilibrium can be indeterminate or nonexistent. Spectral collisions are distinct from failures of finite-horizon equilibrium. Stackelberg leaders and Ramsey planners set an initial costate, and resetting it is time inconsistency; the conserved Ramsey multiplier is tax smoothing, incomplete markets make it a martingale under the marginal-utility pricing measure, and a contract designs the costate's martingale term. Recursive utility gives the costate a value-dependent discount rate and contact geometry.
\end{abstract}

\maketitle

\section*{Introduction}

Adjoint equations appear throughout applied mathematics, wherever a forward evolution is paired with a backward one: in optimal control, as the costate equation of the Pontryagin maximum principle \cite{Pontryagin1962}; in transport theory, as the backward equation dual to the continuity equation; in numerical analysis, as the propagation of derivatives in reverse-mode automatic differentiation; and in macroeconomics, as the evolution of a shadow price.

This article develops the common structure behind these equations. In each case, the forward dynamics are lifted to the cotangent bundle $\Cot\mathcal{M}$, which is the phase space of mechanics, and the lifted system preserves a bilinear pairing that is a Euclidean inner product in finite dimensions, an $L^2$ pairing for fields, a likelihood in statistics, or a present value in economics. Throughout, costate, adjoint variable, shadow price, and marginal cost are names for the same object in different disciplines, and with a common sign convention the costate equation is
\begin{equation}
\label{eq:identity}
\dot{p} = -\nabla_x H.
\end{equation}
The adjoint structure behind this identity connects symplectic geometry to applications such as the evolution of a wealth distribution.

This paper is organized as follows. Sections~\ref{sec:lift} to~\ref{sec:discretization} develop the geometry, from the cotangent lift and its conservation law to discretizations that preserve the pairing exactly; Sections~\ref{sec:lqmodel} and~\ref{sec:lqgeom} reduce a linear-quadratic MFG of controls to its mean state and mean marginal cost and develop its spectral geometry; Sections~\ref{sec:lqecon} to~\ref{sec:recursive} turn to macroeconomics, where equilibrium, commitment, and preferences each act on the adjoint structure differently; and Section~\ref{sec:discussion} relates the results to computational methods.

Beyond assembling these correspondences, the paper makes four contributions to the linear-quadratic theory. First, the Hamiltonian structure and Lagrangian stable graph that Alvarez and Argente \cite{AlvarezArgente2026} obtain for the discounted multidimensional game without spillovers persist with a common scalar drift spillover, which moves the center of the spectral pairing, and their uniqueness result persists when the spillover is nonnegative. Second, a symplectic shear shows that the hypothesis under which they obtain mode-by-mode comparative statics for state complementarity is a gradient condition on the mean drift, and that oscillating modes on the stable graph, Krein collisions, and examples in which their matrix $E$ is positive definite yet no equilibrium exists all require a drift that is not a gradient. Third, spectral collisions and failures of finite-horizon equilibrium are distinct events, and in a two-state example, a collision creates the stable graph and removes failures at long horizons. Fourth, on an infinite horizon, a spillover separates the center of the pairing from the discount threshold, so that, by the counting of Blanchard and Kahn \cite{BlanchardKahn1980}, equilibrium can be indeterminate or fail to exist even while the eigenvalues are real, an effect that ref.~\cite{QELQMFGExt} exhibits for mixed state--action interactions with one state. We also interpret tax smoothing, time inconsistency, and incomplete markets as conservation, resetting, and martingale forms of one costate law.

Several of these systems prescribe state and adjoint data at different endpoints of the time interval, and Table~\ref{tab:types} classifies the resulting boundary-value problems using the numbering of generating functions in mechanics; the four types share the same conservation law and differ only in which endpoint data are prescribed.

\begin{table}[ht]
\centering
\caption{Four types of two-point boundary-value problems, classified by the endpoint data that are prescribed; data not listed are free, and all four types share the same conservation law.}
\begin{tabularx}{\linewidth}{llX}
\toprule
\textbf{Type} & \textbf{Prescribed data} & \textbf{Instances}\\
\midrule
I & $x(0),\ x(T)$ & optimal transport; Schr\"odinger bridge; diffusion models\\
II & $x(0),\ p(T)$ & adjoint sensitivity; filtering and smoothing\\
III & $x(T),\ p(0)$ & mean field games; Stackelberg and Ramsey plans; contracts\\
IV & $p(0),\ p(T)$ & the MFG planning problem \cite{Porretta2014}: particle-level Type I expressed in field variables\\
\bottomrule
\end{tabularx}

\addtabletext{Types depend on the variables in which a problem is written. At the particle level an MFG prescribes $x(0)$ and $p(T)$, which is Type~II; in the field variables of Section~\ref{sec:variational}, the state is the value $u$, with terminal data, and the adjoint is the density $m$, with initial data, which is Type~III. The same passage from particle to field variables exchanges Types I and IV, and the planning problem prescribes $m(0)$ and $m(T)$ while leaving $u$ free. The LQ reduction of Section~\ref{sec:lqmodel} prescribes a particle-level initial state and a terminal cost, i.e., a relation between mean state and costate rather than a fixed terminal costate (SI Appendix, Section~\ref{sec:S-geometry}).}
\label{tab:types}
\end{table}

We use the minimization convention in the mathematical sections: for a running cost $L$, a control $\alpha$, and dynamics $f$, the control Hamiltonian is $H(x,p,\alpha) = p^{T}f(x,\alpha) + L(x,\alpha)$, and in the field setting, with running cost $L(x,\alpha,m)$, we use the Legendre--Fenchel transform $H(x,p,m) = \sup_\alpha\{-p\cdot\alpha - L(x,\alpha,m)\}$, which is the negative of the minimized control Hamiltonian with $f=\alpha$. The optimal feedback is then $\alpha^{*} = -D_pH$, and the field characteristics satisfy $\dot x = -D_pH$ and $\dot p = \nabla_x H$, which are Hamilton's equations in reversed time (Section~\ref{sec:variational}). The linear-quadratic application also minimizes costs and uses the control Hamiltonian, so its costate is a marginal cost and \eqref{eq:identity} holds with the sign shown. Thus, \eqref{eq:identity} refers to the control Hamiltonian: with the Legendre--Fenchel Hamiltonian of Sections~\ref{sec:transport} to~\ref{sec:discretization} it reads $\dot p=+\nabla_xH$, and Sections~\ref{sec:plans} and~\ref{sec:recursive} follow the economic literature in maximizing values: in Section~\ref{sec:recursive} the costate is a marginal value, and in Section~\ref{sec:plans} we define the costate $\chi$ as minus a marginal value. Throughout, we take formal adjoints in the $L^2$ pairing $\inner{a}{b} = \int_0^T\!\int_{\R^d} a\,b\,dx\,dt$, denote matrix transposes by $A^{T}$, and assume the regularity needed for each formal calculation, together with decay of the fields at spatial infinity.

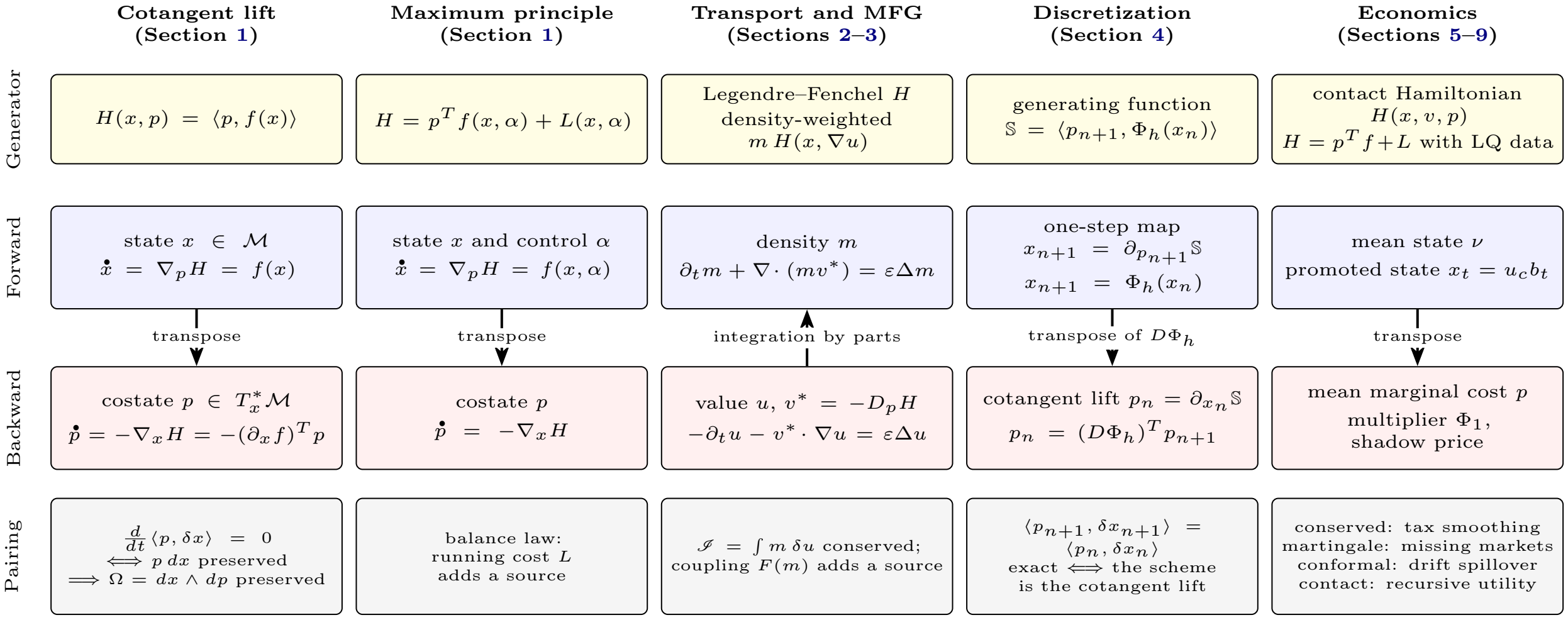
\begin{figure}[!htb]
\centering
\resizebox{\linewidth}{!}{%
\renewcommand{\scriptsize}{\fontsize{6}{7}\selectfont}\renewcommand{\tiny}{\fontsize{5}{6}\selectfont}\hyphenpenalty=10000 %
\begin{tikzpicture}[
  font=\scriptsize,
  cell/.style={draw, rounded corners=2pt, align=center, inner sep=3pt, minimum height=1.15cm, text width=3.05cm},
  ham/.style={cell, minimum height=1.0cm, fill=yellow!12},
  fwd/.style={cell, fill=blue!6},
  bwd/.style={cell, fill=red!6},
  pair/.style={cell, minimum height=1.3cm, font=\tiny, fill=gray!8},
  head/.style={align=center, font=\scriptsize\bfseries},
  adj/.style={-{Stealth}, thick},
  lab/.style={font=\tiny, fill=white, inner sep=1pt},
  x=3.42cm, y=1cm
]
\node[head] at (0,4.55) {Cotangent lift\\(Section~\ref{sec:lift})};
\node[head] at (1,4.55) {Maximum principle\\(Section~\ref{sec:lift})};
\node[head] at (2,4.55) {Transport and MFG\\(Sections~\ref{sec:transport}--\ref{sec:variational})};
\node[head] at (3,4.55) {Discretization\\(Section~\ref{sec:discretization})};
\node[head] at (4,4.55) {Economics\\(Sections~\ref{sec:lqmodel}--\ref{sec:recursive})};

\node[ham] (h0) at (0,3.5) {$H(x,p)=\langle p,f(x)\rangle$};
\node[ham] (h1) at (1,3.5) {$H=p^{T}f(x,\alpha)+L(x,\alpha)$};
\node[ham] (h2) at (2,3.5) {Legendre--Fenchel $H$\\[1pt] density-weighted $m\,H(x,\nabla u)$};
\node[ham] (h3) at (3,3.5) {generating function\\[1pt] $\mathbb S=\langle p_{n+1},\Phi_h(x_n)\rangle$};
\node[ham] (h4) at (4,3.5) {contact Hamiltonian $H(x,v,p)$ \\$H=p^{T}f+L$ with LQ data};

\node[fwd] (f0) at (0,1.95) {state $x\in\mathcal M$\\[2pt] $\dot x=\nabla_pH=f(x)$};
\node[fwd] (f1) at (1,1.95) {state $x$ and control $\alpha$\\[2pt] $\dot x=\nabla_pH=f(x,\alpha)$};
\node[fwd] (f2) at (2,1.95) {density $m$\\[2pt] $\partial_t m+\nabla\!\cdot(m v^{*})=\varepsilon\Delta m$};
\node[fwd] (f3) at (3,1.95) {one-step map $x_{n+1}=\partial_{p_{n+1}}\mathbb S$\\[2pt] $x_{n+1}=\Phi_h(x_n)$};
\node[fwd] (f4) at (4,1.95) {mean state $\nu$\\[2pt] promoted state $x_t=u_cb_t$};

\node[bwd] (b0) at (0,0.15) {costate $p\in\Cot_x\mathcal M$\\[2pt] $\dot p=-\nabla_xH=-(\partial_x f)^{T}p$};
\node[bwd] (b1) at (1,0.15) {costate $p$\\[2pt] $\dot p=-\nabla_xH$};
\node[bwd] (b2) at (2,0.15) {value $u$, $v^{*}=-D_pH$\\[2pt] $-\partial_t u-v^{*}\!\cdot\nabla u=\varepsilon\Delta u$};
\node[bwd] (b3) at (3,0.15) {cotangent lift $p_n=\partial_{x_n}\mathbb S$\\[2pt] $p_n=(D\Phi_h)^{T}p_{n+1}$};
\node[bwd] (b4) at (4,0.15) {mean marginal cost $p$\\[2pt] multiplier $\Phi_1$, shadow price};

\foreach \i/\t in {0/transpose, 1/transpose, 3/transpose of $D\Phi_h$, 4/transpose}
  \draw[adj] (f\i) -- node[lab] {\t} (b\i);
\draw[adj] (b2) -- node[lab] {integration by parts} (f2);

\node[pair] (p0) at (0,-1.4) {$\tfrac{d}{dt}\langle p,\delta x\rangle=0$\\ $\Longleftrightarrow$ $p\,dx$ preserved\\ $\Longrightarrow$ $\Omega=dx\wedge dp$ preserved};
\node[pair] (p1) at (1,-1.4) {balance law:\\ running cost $L$ adds a source};
\node[pair] (p2) at (2,-1.4) {$\mathscr I=\int m\,\delta u$ conserved;\\ coupling $F(m)$ adds a source};
\node[pair] (p3) at (3,-1.4) {$\langle p_{n+1},\delta x_{n+1}\rangle=\langle p_n,\delta x_n\rangle$\\ exact $\Longleftrightarrow$ the scheme is the cotangent lift};
\node[pair] (p4) at (4,-1.4) {conserved: tax smoothing\\ martingale: missing markets\\ conformal: drift spillover\\ contact: recursive utility};

\node[rotate=90, font=\scriptsize] at (-0.6,3.5) {Generator};
\node[rotate=90, font=\scriptsize] at (-0.6,1.95) {Forward};
\node[rotate=90, font=\scriptsize] at (-0.6,0.15) {Backward};
\node[rotate=90, font=\scriptsize] at (-0.6,-1.4) {Pairing};
\end{tikzpicture}}
\caption{The adjoint structure across the settings of the paper. In each column, the top row describes the scalar function which generates the adjoint structure. The forward equation with initial data (second row) and the backward equation with terminal data (third row) are derivatives of the generator with respect to the adjoint and primal variables, respectively. The arrow runs from the primal variable to its adjoint, labeled by the operation that realizes the adjoint in that setting. The bottom row records what happens to the pairing: it is conserved for the cotangent lift, obeys a balance law when a running cost or population coupling is present, is preserved exactly by discretizations that are cotangent lifts of the state method, and in the economic applications is conserved, becomes a martingale, is rescaled, or is replaced by a contact pairing.}
\label{fig:adjoint-structure}
\end{figure}

Figure~\ref{fig:adjoint-structure} summarizes the unified adjoint structure developed in this paper, across the variety of settings considered.

\section{The cotangent lift and its conservation law}
\label{sec:lift}

Let $x \in \mathcal{M}$ be a state evolving on an $n$-dimensional manifold according to $\dot{x} = f(x)$. A perturbation of the state satisfies the \emph{variational equation}, or tangent lift, $\dot{\delta x} = \frac{\partial f}{\partial x}\,\delta x$; it lies in $\Tan_x \mathcal{M}$ and evolves forward under the linearized flow. To construct the adjoint system, we pair a covector $p \in \Cot_x \mathcal{M}$ with the tangent vector $f(x) \in \Tan_x\mathcal{M}$, which defines the \emph{formal Hamiltonian}
\begin{equation}
H(x,p) = \inner{p}{f(x)} = p^{T}f(x).
\end{equation}
The formal Hamiltonian lifts the system to the cotangent bundle $\Cot \mathcal{M}$: Hamilton's state equation, $\dot{x} = \nabla_p H = f(x)$, recovers the original dynamics, and the costate satisfies
\begin{equation}\label{eq:costate}
\dot{p} = -\nabla_x H = -\Bigl(\tfrac{\partial f}{\partial x}\Bigr)^{T} p,
\end{equation}
which is the adjoint equation. It uses the transposed variational operator and evolves backward from terminal data, and the transpose is what conserves the pairing, since differentiating along the state and costate flows gives
\begin{equation}
\label{eq:qcl}
\frac{d}{dt}\inner{p}{\delta x}
= -\Bigl(\bigl(\tfrac{\partial f}{\partial x}\bigr)^{T}p\Bigr)^{T}\delta x + p^{T}\tfrac{\partial f}{\partial x}\,\delta x = 0.
\end{equation}
Thus, $p(t)$ preserves its pairing with every state variation, which is the \emph{adjoint-variational quadratic conservation law} \cite{TrLe2024}.

The same law is the preservation of the Liouville form $p\,dx$, and it implies symplecticity. A change in the initial condition produces a full perturbation $\xi = (\delta x, \delta p)$, on which $p\,dx$ takes the value $\inner{p}{\delta x}$, independently of $\delta p$, so that \eqref{eq:qcl} for all $p$ and $\delta x$ states that the flow preserves $p\,dx$, and hence the symplectic form $\Omega = dx \wedge dp = -d(p\,dx)$. If the state equation does not involve $p$, the law also forces the costate equation~(\ref{eq:costate}), so the flow is the cotangent lift of the state flow. Symplecticity is the weaker property, and it implies \eqref{eq:qcl} only when the costate equation is linear in $p$: then $\zeta = (0,p)$ also solves the linearized equations, and $\Omega(\xi,\zeta) = \inner{p}{\delta x}$ is conserved. Indeed, for $\dot p = A(x)p$, symplecticity forces \eqref{eq:costate}, since the $dx\wedge dp$ part of $d\,\iota_Z\Omega = 0$, with $Z$ the vector field of the system, reads $A + (\partial f/\partial x)^{T} = 0$. A running cost keeps the flow symplectic but replaces \eqref{eq:qcl} by a balance law.

\subsection*{The maximum principle}
The Pontryagin maximum principle applies the adjoint structure to controlled systems. Consider the problem of minimizing $J = \int_0^T L(x,\alpha)\,dt + C(x(T))$ subject to the state dynamics $\dot{x} = f(x,\alpha)$ with $x(0) = x_0$. Attaching a multiplier $p(t)$ to the dynamics and integrating by parts transfers the time derivative from $\delta x$ to $p$; stationarity in the interior then gives the \emph{costate equation} $\dot p = -(\partial f/\partial x)^{T}p - (\partial L/\partial x)^{T}$, and the boundary term gives the \emph{transversality condition} $p(T) = \nabla_x C(x(T))$. With $H = p^{T}f + L$, the state and costate equations are $\dot x = \nabla_p H$ and $\dot p = -\nabla_x H$, and the running cost thus adds a source term to the cotangent lift.

In operator form, integration by parts transfers $\mathcal{V} = \frac{d}{dt} - \frac{\partial f}{\partial x}$ from the state variation to the multiplier, and the resulting operator is its formal adjoint, $\mathcal{V}^{*} = -\frac{d}{dt} - (\frac{\partial f}{\partial x})^{T}$. Thus, the costate evolves under the \emph{exact adjoint} of the linearized forward dynamics, and at each time it gives the marginal cost, or shadow price, of the state. The field equations below use the same integration by parts argument.

Equation~(\ref{eq:qcl}) also yields an efficient method for adjoint sensitivity. To find the gradient of a terminal cost $C(x(T))$ with respect to the initial condition, we integrate the adjoint equation backward from $p(T) = \nabla_x C$, and conservation gives $\inner{p(0)}{\delta x_0} = \inner{\nabla_x C}{\delta x(T)}$. One backward solve therefore returns the entire gradient, so $\mathcal{O}(1)$ backward integrations replace $\mathcal{O}(n)$ forward integrations; this property underlies reverse-mode automatic differentiation and the optimal control interpretation of backpropagation \cite{SanzSerna2016}.

\section{From advection to the mean field game adjoint pair}
\label{sec:transport}

Integration by parts over space and time extends the adjoint structure to fields. A velocity field $v$ transports a density $m(t,x)$ according to the continuity equation $\mathcal{T}[m] = \dt m + \diver(m v) = 0$, which evolves forward from $m(0,\cdot) = m_0$, and under the $L^2$ pairing integration by parts gives $\mathcal{T}^{*}[\phi] = -\dt\phi - v\cdot\grad\phi$, the backward transport operator acting on an observable $\phi$. If $\mathcal{T}[m] = 0$ and $\mathcal{T}^{*}[\phi] = 0$, the boundary terms give $\int\phi(T,x)m(T,x)\,dx = \int\phi(0,x)m(0,x)\,dx$, which is the field version of \eqref{eq:qcl}: the divergence term adjusts the density to conserve mass, while the observable follows streamlines without a divergence term, so its pairing with the density conserves expectation.

Note that the direction of time does not determine which variable is dual. A density represents a measure on the state space $\mathcal{X}$, $m \in \mathscr{M}(\mathcal{X}) \cong (C_0(\mathcal{X}))^{*}$; the generator $\mathcal{A}$ acts on observables, while the density evolves under its adjoint $\mathcal{A}^{*}$, so the density plays the role of the costate in the pairing. We retain this operator convention: the value equation is primal and the density equation is its adjoint, a distinction that also matters in the economic examples.

Mean field games combine optimal control with transport \cite{LasryLions2007,HuangMalhameCaines2006}. Consider a symmetric $N$-player game in which the players interact only through the empirical measure of their states. Under propagation of chaos, the limit $N \to \infty$ gives a deterministic population density $m(t,x)$; dynamic programming gives the representative agent a backward Hamilton--Jacobi--Bellman (HJB) equation; and since every agent uses the same optimal feedback $\alpha^{*} = -D_pH$, the density of the controlled diffusion satisfies a forward Fokker--Planck--Kolmogorov (FPK) equation. With diffusion coefficient $\varepsilon\geq0$, the macroscopic Nash equilibrium solves the coupled system
\begin{equation}
\label{eq:mfg-system}
\begin{cases}
-\dt u - \varepsilon\Lap u + H(x,\grad u,m) = 0, & u(T,x) = g(x,m(T,\cdot)),\\[2pt]
\dt m - \varepsilon\Lap m - \diver\bigl(m\,D_pH(x,\grad u,m)\bigr) = 0, & m(0,x) = m_0(x).
\end{cases}
\end{equation}
The central observation of this section is that the forward FPK equation is the exact formal adjoint of the frozen-policy transport part of the linearized backward HJB equation. The statement concerns the transport operator alone; the coupling terms of the full linearization remain on the backward side. To see the adjoint relation, set $v^{*} = -D_pH$ and hold this equilibrium velocity fixed; the linearized value operator is
\begin{equation}
\mathcal{L}[u] = -\dt u - \varepsilon\Lap u - v^{*}\!\cdot\grad u.
\end{equation}
Integration by parts transfers the derivatives to $m$, and since the Laplacian is self-adjoint its sign is unchanged, so the adjoint operator is
\begin{equation}
\mathcal{L}^{*}[m] = \dt m - \varepsilon\Lap m + \diver(m\,v^{*}),
\end{equation}
whose vanishing is the FPK equation in \eqref{eq:mfg-system}. The forward equation conserves mass and the homogeneous backward transport equation preserves the value--density pairing, and Nash self-consistency links the two equations: the value determines the optimal velocity, which in turn determines the operator.

The calculation uses two facts, that integration by parts transfers the transport derivative and that the diffusion operator is self-adjoint; both extend to Riemannian manifolds and to nonlocal diffusion generated by a self-adjoint Dirichlet form (SI Appendix, Section~\ref{sec:S-field}). A generator that is not self-adjoint enters the dual equation through its adjoint; for the Poisson income switching in the economic models below, this operation is a matrix transpose, which numerical methods must use as well.

\section{The variational structure of the MFG system}
\label{sec:variational}

The adjoint structure also gives a variational principle. Consider the inviscid system on a domain $\mathcal X\subseteq\R^d$ with a separable coupling $F(m)$, in which the value equation is $-\dt u + H(x,\grad u) = F(m)$ with $u|_{t=T} = u_1$ and the density equation is $\dt m - \diver(D_pH(x,\grad u)\,m) = 0$ with $m|_{t=0} = m_0$. In the decoupled case $F \equiv 0$, these equations are the stationarity conditions of the action
\begin{equation}
\label{eq:action}
\mathcal{S}[m,u] = \int_0^T\!\!\int_{\mathcal X} m\,\bigl(-\dt u + H(x,\grad u)\bigr)\,dx\,dt - \int_{\mathcal X} m_0\,u(0,\cdot)\,dx, \qquad \delta \mathcal{S} = 0.
\end{equation}
Varying $m$ gives the Hamilton--Jacobi equation, and varying $u$, which is free at $t=0$, gives the continuity equation after integration by parts in time and space, with the boundary term supplying the natural condition $m(0) = m_0$.

The field theory uses the \emph{density-weighted Hamiltonian} $H_M[m,u] = m\,H(x,\grad u)$, in which the density plays the role of the costate $p$ and $\int m\,H\,dx$ plays the role of $\inner{p}{f}$. For the kinetic Hamiltonian $H = \tfrac12|p|^2$, \eqref{eq:action} is the value-multiplier form of a transport problem with a terminal cost, which becomes the Benamou--Brenier problem \cite{BenamouBrenier2000} when both marginals are prescribed. A potential coupling $F = \delta\mathcal{F}/\delta m$ makes the coupled system stationary for $\mathcal S-\int_0^T\mathcal F(m)\,dt$, and with the kinetic Hamiltonian this is a second-order Hamiltonian system on Wasserstein space. This system uses the metric of ref.~\cite{JordanKinderlehrerOtto1998}, but its dynamics are conservative, unlike the first-order, dissipative JKO gradient flow, which uses the same metric.

The boundary data in \eqref{eq:mfg-system} define a Type~III problem in Table~\ref{tab:types}, with terminal state and initial adjoint, the reverse of adjoint sensitivity. A nonlinear equilibrium map connects the two endpoints, so geometry alone does not establish well-posedness. The Lasry--Lions monotonicity condition, $\int (F(m_1)-F(m_2))\,d(m_1-m_2) \ge 0$, states that agents find crowding costly; together with convexity of $H$ in $p$, with strictness in one of the two, it gives uniqueness in the setting considered \cite{LasryLions2007}, while existence holds under regularity assumptions without it. For potential couplings these conditions make $\mathcal F$ convex, so the associated optimal control problem in $(m,mv)$ is convex; they are sufficient but not necessary, and Section~\ref{sec:lqgeom} gives equilibria outside this regime. In linear-quadratic games monotonicity is state substitutability, yet uniqueness can hold under complementarity: on a finite horizon it is a transversality condition on the propagated terminal graph, and on an infinite horizon without drift spillovers it follows from the eigenvalue pairing of a Hamiltonian matrix \cite{AlvarezArgente2026}, while the strength of complementarity governs existence (Section~\ref{sec:lqgeom}).

\subsection*{Conservation laws}
The field version of \eqref{eq:qcl} involves the \emph{adjoint-variational quantity} $\mathscr{I}(t) = \int_{\mathcal X} m\,\delta u\,dx$, which along the flow satisfies the balance law
\begin{equation}
\label{eq:mfg-conservation}
\frac{d}{dt}\,\mathscr{I}(t) = -\int_{\mathcal X} m\,\frac{\delta F}{\delta m}\,\delta m\,dx,
\end{equation}
so that the quantity is conserved in the decoupled case; for nonlocal couplings, $\delta F/\delta m$ is kernel-valued. Discounting rescales the pairing at a constant rate, drift spillovers rescale the reduced symplectic form of Section~\ref{sec:lqgeom} at a constant rate, and a value-dependent Hamiltonian rescales the pairing at a state-dependent rate (Section~\ref{sec:recursive}).

For the decoupled Lagrangian $\mathscr{L} = -m\,\dt u + m\,H$, Noether's theorem gives two further conservation laws: time-translation symmetry conserves the density-weighted energy $E(t) = \int m\,H\,dx$, or $E(t)-\mathcal F(m)$ with a potential coupling, and space-translation symmetry conserves the \emph{density-weighted momentum} $\mathbf{P}(t) = \int m\,\grad u\,dx$. When the Hamiltonian depends explicitly on $x$, the momentum instead satisfies the force law
\begin{equation}
\label{eq:force-law}
\frac{d}{dt}\int_{\mathcal X} m\,\partial_j u\,dx = \int_{\mathcal X} m\,\frac{\partial H}{\partial x_j}\,dx,
\end{equation}
which is the population-level Noether balance corresponding to \eqref{eq:identity}; the sign differs from \eqref{eq:identity} only because $H$ here is the negative of the minimized control Hamiltonian. Viscosity does not affect this momentum balance, since self-adjointness cancels the two diffusion terms, but it adds a source to the energy balance, which is nonnegative when the running state cost is superharmonic and acquires a Ricci term on a curved state space (SI Appendix, Section~\ref{sec:S-field}).

\subsection*{Characteristics and stochastic costates}
For the decoupled system, the field equations reduce along characteristics to a finite-dimensional adjoint system: the density follows $\dot x = -D_pH(x,\grad u)$, the momentum $p(t) = \grad u(t,x(t))$ satisfies $\dot p = \nabla_x H(x,p)$, and in reversed time the pair satisfies Hamilton's canonical equations. An empirical $N$-agent measure solves the inviscid continuity equation exactly when each agent follows the characteristic ODE with its own costate, which connects the particle dynamics to the field description and its mean-field limit. With diffusion, the costate satisfies the \emph{backward stochastic differential equation}
\begin{equation}
\label{eq:bsde}
dp_t = \nabla_x H(X_t,p_t)\,dt + Z_t\,dW_t, \qquad p_T = \nabla_x g(X_T,m(T)), \qquad Z_t = \sqrt{2\varepsilon}\,D^2u(t,X_t),
\end{equation}
where the martingale integrand $Z_t$ ensures adaptedness when the terminal data depend on the random endpoint \cite{PardouxPeng1990}. The formula identifies $Z_t$ with the Hessian of the value, scaled by the volatility $\sqrt{2\varepsilon}$.

\subsection*{Type~II: uncertainty quantification, filtering, and assimilation}
Statistical problems provide the Type~II examples in Table~\ref{tab:types}. For an expected observable $\mathcal{Q} = \inner{\phi(T)}{m(T)}$ of an uncertain input, the conserved pairing gives $\mathcal{Q} = \inner{\phi(0)}{m_0}$, so one backward solve yields every component of $\grad_\theta \mathcal{Q}$. In filtering, the forward Zakai equation and the backward information filter preserve a pairing equal to the likelihood of the observation record \cite{Pardoux1979}, as do the forward--backward algorithm for hidden Markov models \cite{BaumEtAl1970} and the Kalman--Bucy smoother \cite{KalmanBucy1961}, and a backward pass that is the exact transpose of the forward pass gives exact likelihood gradients, as in the adjoint of 4D-Var \cite{TalagrandCourtier1987}.

\section{Structure-preserving discretization}
\label{sec:discretization}

Discretizing a forward equation and then forming its adjoint need not give the same result as discretizing the continuous adjoint. The \emph{optimize-then-discretize} approach forms the continuous adjoint first, whereas the \emph{discretize-then-optimize} approach differentiates the discrete program exactly, and an inconsistent implementation of the former can return a quantity that is not a gradient \cite{TrSoLe2024}. Agreement depends on preservation of the discrete quadratic conservation law
\begin{equation}
\label{eq:discrete-qcl}
\inner{p_1}{\delta x_1} = \inner{p_0}{\delta x_0}.
\end{equation}
For Runge--Kutta integration, Sanz-Serna \cite{SanzSerna2016} shows that forming the adjoint and discretizing commute exactly when the combined discretization is symplectic. Differentiating a Runge--Kutta forward solve implicitly applies a symplectic partitioned Runge--Kutta method to the state and continuous adjoint equations. Refs.~\cite{TrLe2024,TrSoLe2024} extend this result beyond Runge--Kutta methods: time integration and adjoint formation commute exactly when the adjoint method is the cotangent lift of the state method, and for a given state integrator this lift is the unique scheme that satisfies \eqref{eq:discrete-qcl}.

In infinite dimensions, the adjoint must also use the correct duality pairing. A Galerkin discretization with mass matrix $\mathbf{G}$ gives the discrete adjoint $\mathbf{G}^{-1}\mathbf{L}_h^{T}\mathbf{G}$ of an operator $\mathbf{L}_h$, and the Euclidean transpose $\mathbf{L}_h^{T}$ alone generally uses the wrong pairing; Section~\ref{sec:recursive} applies this distinction to the numerical methods of heterogeneous-agent macroeconomics.

Treating space and time symmetrically gives a local conservation law \cite{TranLeok2022,BridgesReich2001,VankerschaverLiaoLeok2013}: the inviscid MFG is a degenerate multi-symplectic system, in which the density is the momentum conjugate to the value, and on solutions its presymplectic forms $\omega=-dm\wedge du$ and $\boldsymbol\kappa=d\boldsymbol\pi\wedge du$, with $\boldsymbol\pi=m\,D_pH$ the spatial polymomentum, satisfy the \emph{multi-symplectic form formula}
\begin{equation}
\label{eq:msff}
\partial_t\omega + \nabla\cdot\boldsymbol{\kappa} = 0,
\end{equation}
which expresses the duality locally, through the faces of each space-time cell; a staggered box scheme makes the discrete FPK stencil the exact transpose of the linearized HJB stencil (SI Appendix, Section~\ref{sec:S-field}). For the reduced LQ game of Section~\ref{sec:lqgeom}, the implicit midpoint rule applied to the shifted Hamiltonian matrix and followed by the conformal factor preserves the scaled pairing exactly and converges at second order (SI Appendix, Section~\ref{sec:S-numerics}).

\section{The linear-quadratic MFG: exact reduction}
\label{sec:lqmodel}

We illustrate the framework with a linear-quadratic (LQ) mean field game of controls, adapted from Li, Mou, Wu, and Zhou \cite{LiMouWuZhou2023}, in which the agents interact through the mean action as well as the mean state: each agent chooses an action that changes a state, pays for departures from targets set by the population, and is affected by the population averages through the state dynamics. Explicit solutions of LQ games go back to refs.~\cite{HuangCainesMalhame2007,CarmonaDelarueLachapelle2013}, and ref.~\cite{AlvarezArgente2026} reviews the more recent literature. We first treat a scalar specialization with linear population effects and idiosyncratic noise, and Section~\ref{sec:lqgeom} then extends the geometry to reciprocal vector interactions; the SI Appendix states the assumptions and derives the finite-horizon solutions.

Let $\nu_t = \E[x_t]$ be the mean state and $\mu_t = \E[\alpha_t]$ the mean action. Each agent takes these paths as given and minimizes
\begin{equation}
\label{eq:lq-model}
\begin{aligned}
J(\alpha;\nu,\mu)
&= \tfrac12\E\!\left[\int_0^T
\left\{Q(x_t+c_\ell\nu_t)^2+R(\alpha_t+c_h\mu_t)^2\right\}dt
+G(x_T+c_g\nu_T)^2\right],\\
dx_t&=(Ax_t+B\alpha_t+c_f\nu_t+c_b\mu_t)\,dt+\sigma\,dW_t,
\end{aligned}
\end{equation}
where $Q,G\geq0$, $R>0$, and $1+c_h\neq0$, the initial state has a finite second moment, and the Brownian motion $W$ is specific to each agent, so that there is no common noise; the horizon is finite and there is no discount. The coefficients $c_\ell,c_h,c_g$ move the cost targets, so that the state target is $-c_\ell\nu$, for example, while the coefficients $c_f,c_b$ transmit the population averages into the drift. With $c_\ell<0$ an agent's state target moves with the population mean, so states are strategic complements, and $c_h<0$ makes actions complements in the same way. At equilibrium, the population's optimal actions reproduce the paths $(\nu,\mu)$.

Let $u(t,x)$ be the individual cost-to-go, and define the \emph{mean marginal cost} by $p(t)=\E[u_x(t,x_t)]=\int m u_x\,dx$, which is the density-weighted momentum of Section~\ref{sec:variational}. The individual optimality condition is $\alpha^*=-Bu_x/R-c_h\mu$, and averaging it solves the mean-action fixed point,
\begin{equation}
\label{eq:lq-aggregate-action}
\mu=-\frac{B}{R(1+c_h)}\,p,
\end{equation}
so that the mean marginal cost determines the mean action. Taking expectations in the individual state and costate equations now closes the equilibrium on two variables: with $q_*=Q(1+c_\ell)$ and $d_*=B(B+c_b)/[R(1+c_h)]$, we obtain
\begin{equation}
\label{eq:lq-2n-system}
\frac{d}{dt}\begin{bmatrix}p\\ \nu\end{bmatrix}
=K\begin{bmatrix}p\\ \nu\end{bmatrix},
\qquad
K=\begin{bmatrix}-A&-q_*\\-d_*&A+c_f\end{bmatrix},
\qquad
\nu(0)=\E[x_0],\quad p(T)=G(1+c_g)\nu(T).
\end{equation}
In particular, $\dot p=-Ap-q_*\nu$ is the momentum balance law, in which the quadratic state costs supply the force, so $p$ need not be conserved. At this particle level the roles are those of Section~\ref{sec:lift}, with $\nu$ the state and $p$ the costate; in the field variables of Section~\ref{sec:transport} they are reversed (Table~\ref{tab:types}).

The reduction is exact for any initial distribution with a finite second moment and does not require a Gaussian population. To recover individual behavior, we write $u_x=P_t(x-\nu)+p$, where the curvature $P_t$ solves the individual Riccati equation with terminal value $G$. This equation contains none of the population couplings (SI Appendix, Section~\ref{sec:S-reduction}), so the couplings act through the aggregate path $p$ while $P_t$ governs individual deviations from the mean, and the additive level of $u$ follows from one further scalar equation.

\section{Symplectic spectral geometry of the LQ equilibrium}
\label{sec:lqgeom}

The mean-state effect on the drift has a direct geometric meaning. With $\mathcal{Y}=(p,\nu)$ and $\mathbb{J}=\left[\begin{smallmatrix}0&-1\\1&0\end{smallmatrix}\right]$, the reduced generator satisfies
\begin{equation}
\label{eq:lq-conformal-conservation}
K^{T}\mathbb{J}+\mathbb{J}K=c_f\mathbb{J},
\qquad
e^{-c_ft}\omega(\mathcal{Y}^1(t),\mathcal{Y}^2(t))=\text{constant},
\qquad \omega(v,w)=v^{T}\mathbb{J}w,
\end{equation}
i.e., the flow is \emph{conformally symplectic} and rescales symplectic area at the rate $c_f$, and the shifted matrix $M=K-c_fI_2/2$ is Hamiltonian. With one state this identity holds for every $2\times2$ matrix, with $\tr K$ in place of $c_f$, so its content is that the rate is the drift spillover; with several states it becomes a restriction (Proposition~\ref{prop:md-main-graph}). Population spillovers cause the rescaling even though the agents do not discount, and a potential for the full game requires separate conditions. Discounting at rate $\rho$ adds to the rate and moves the center to $(\rho+c_f)/2$ (SI Appendix, Section~\ref{sec:S-discount}).

The two eigenvalues therefore form a pair about $c_f/2$,
\begin{equation}
\label{eq:lq-scalar-eigenvalues}
\lambda_\pm=\frac{c_f}{2}\pm
\sqrt{\left(A+\frac{c_f}{2}\right)^2+d_*q_*},
\qquad \lambda_++\lambda_-=c_f.
\end{equation}
A negative radicand gives a complex pair, and at zero the eigenvalues meet on the symmetry line.

\subsection*{Equilibrium as a graph}
The terminal condition in \eqref{eq:lq-2n-system} is a line in the $(p,\nu)$ plane, and if we evolve this line backward to time zero, a unique equilibrium for every initial mean exists exactly when the resulting line projects invertibly onto the $\nu$ axis; this is the boundary transversality condition. SI Appendix, Section~\ref{sec:S-geometry} gives an explicit test using $e^{-TK}$ and a simple sufficient condition, namely $d_*\geq0$, $q_*\geq0$, and $G(1+c_g)\geq0$.

At any time at which the propagated line projects invertibly, it has the form $p=s(t)\nu$, which is the equilibrium graph, and if the projection stays invertible throughout $[0,T]$, the graph gives a global decoupling field with generating function $s(t)\nu^2/2$. Each such line is Lagrangian, as is every one-dimensional subspace of a symplectic plane. Note that the graph generally changes with time and need not be an invariant eigenspace.

The graph also records how the value responds to the population: since $u_x=P_tx+[s(t)-P_t]\nu$, the mixed state--measure derivative of the value $U(t,x,m)$ is $\partial_x\partial_mU=s(t)-P_t$, with $\partial_m$ the Lions derivative \cite{CardaliaguetDelarueLasryLions2019}. This is an explicit example of the derivative that a master equation solver learns, and its stationary discounted counterpart is, up to sign, the cross coefficient of the quadratic master-equation solution constructed by Alvarez and Argente \cite{AlvarezArgente2026} (SI Appendix, Section~\ref{sec:S-geometry}).

\subsection*{Admissibility on an infinite horizon}
With discount rate $\rho$ the generator becomes $K_\rho=K+\operatorname{diag}(\rho,0)$, whose eigenvalues form a pair about $(\rho+c_f)/2$ with radicand $\Delta_\rho=(A+\tfrac12(c_f-\rho))^2+d_*q_*$. An infinite-horizon equilibrium has a mean path that is square-integrable under the discount, which restricts it to eigenvalues below $\rho/2$, a threshold set by the agents' discounting alone; we assume $\rho>0$, $d_*\neq0$, and that the individual discounted problem has a stabilizing Riccati solution (SI Appendix, Section~\ref{sec:S-infinite}).

For $c_f=0$ the threshold is the center. As state complementarity grows, the mean first decays; it stays put when $\lambda_-$ reaches zero; it then grows, but more slowly than $e^{\rho t/2}$, so that the equilibrium is stable relative to the symmetry line without decaying; and existence ends at the collision $\Delta_\rho=0$, where the pair meets at the center. These are the four scalar regimes of Alvarez and Argente \cite{AlvarezArgente2026}, whereas beyond the collision a finite-horizon equilibrium still exists except at isolated horizons (SI Appendix, Section~\ref{sec:S-discount}).

For $c_f\neq0$ the threshold and the center separate. The equilibrium is unique when $\Delta_\rho>c_f^2/4$, while if $\Delta_\rho<c_f^2/4$ both eigenvalues, real or complex, lie on the side of the threshold that contains the center, so that the equilibrium is indeterminate \cite{BenhabibFarmer1994} if $c_f<0$ and fails to exist for a nonzero initial mean if $c_f>0$. This is the counting of Blanchard and Kahn \cite{BlanchardKahn1980} applied to a moved center, and the new possibility is indeterminacy or nonexistence while the eigenvalues are still real, when $0<\Delta_\rho<c_f^2/4$. With several states, described next, the same count applies when $D\succ0$, the shifted generator is hyperbolic, and no eigenvalue lies on the threshold: if some eigenvalue lies between the threshold and the center, equilibria are indeterminate for $c_f<0$, and for $c_f>0$ they exist only for initial means in a lower-dimensional subspace (SI Appendix, Section~\ref{sec:S-infinite}). In one dimension a difference between the two mixed state--action interactions of ref.~\cite{AlvarezArgente2026}, which their symmetric characterization rules out, moves the center in the same way and has the same consequences (ref.~\cite{QELQMFGExt} and SI Appendix, Section~\ref{sec:S-infinite}).

\subsection*{Several interacting state variables}
The geometry extends to a population with several state variables. Let $\nu$ be the vector of mean states and $p$ the vector of mean marginal costs. For $n$ state variables, the exact reduction in SI Appendix, Section~\ref{sec:md-si} gives
\begin{equation}
\label{eq:md-main-generator}
\frac{d}{dt}\begin{pmatrix}p\\\nu\end{pmatrix}
=K\begin{pmatrix}p\\\nu\end{pmatrix},
\qquad K=\begin{pmatrix}-A^T&-S\\-D&A+c_fI\end{pmatrix},
\end{equation}
where $A$ describes the individual dynamics, the matrices $S$ and $D$ describe how mean states affect marginal costs and how marginal costs affect mean motion, and the scalar $c_f$ measures a common drift spillover across the state components, as in the scalar model. We assume that the drift spillover is the scalar matrix $c_fI$ and that $S=S^T$ and $D=D^T$, which are exactly the conditions under which $K$ is conformally symplectic (SI Appendix, Section~\ref{sec:md-si}), and also that $D\succ0$. The symmetry conditions require reciprocal aggregate effects, which concern payoff cross-derivatives rather than best responses, and the matrices need not commute.

\begin{proposition}[Spectral symmetry and invariant graphs]
\label{prop:md-main-graph}
Let $S=S^T$ and $D=D^T\succ0$. If $\lambda$ is an eigenvalue of $K$, then so are $c_f-\lambda$, $\overline\lambda$, and $c_f-\overline\lambda$, and these eigenvalues can coincide. If no eigenvalue lies on the line $\operatorname{Re}\lambda=c_f/2$, then the modes to the left of this line form a unique invariant graph $p=\Pi\nu$ with this spectral property, and the matrix $\Pi$ is symmetric. Thus, the graph is Lagrangian, i.e., the symplectic form vanishes on it.
\end{proposition}

For $c_f=0$ and with discounting, this is the structure behind Propositions~5, 6, and~8 of Alvarez and Argente \cite{AlvarezArgente2026}, and the invertibility of the state projection uses their argument (SI Appendix, Section~\ref{sec:md-si}). The graph assigns a mean marginal cost to each mean state, and its generating function is $\nu^T\Pi\nu/2$. Stability here is measured relative to the symmetry line, so actual decay requires negative real parts. For a finite-horizon equilibrium, one propagates the terminal graph backward, and uniqueness for every initial mean requires its state projection to be invertible at the initial time, as in the scalar case.

\begin{figure}[t]
\centering
\includegraphics[width=\linewidth]{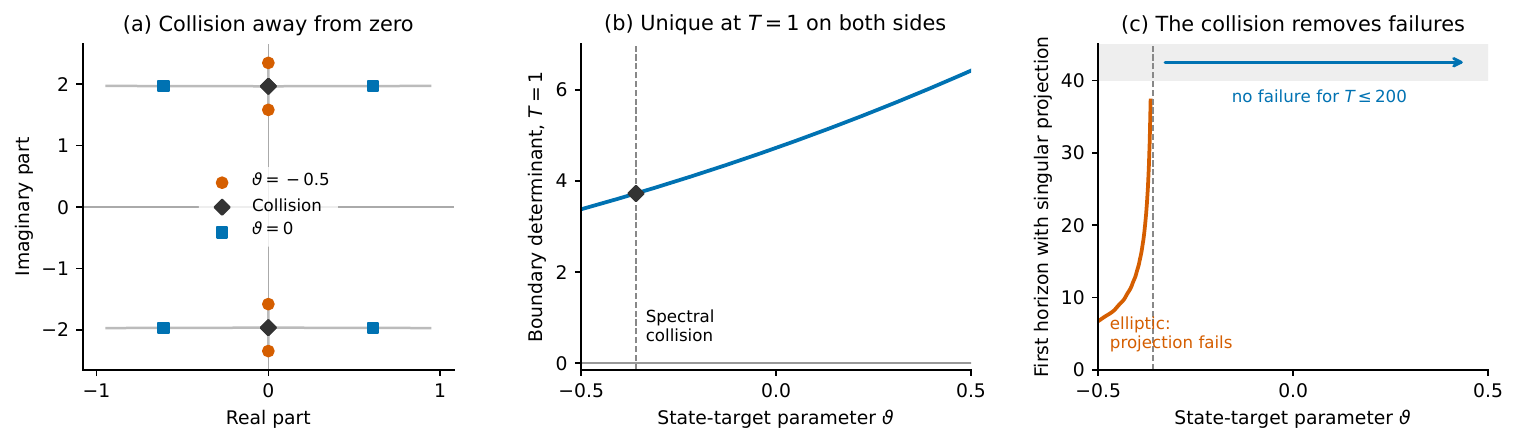}
\caption{A spectral collision removes failures of the finite-horizon equilibrium. In the two-state example of SI Appendix, Section~\ref{sec:md-si}, $B=Q=R=G=I_2$, the drift is $A=\left(\begin{smallmatrix}-0.04&-2\\2&-0.04\end{smallmatrix}\right)$, a rotation at rate $2$ with decay $0.04$, the drift spillover is $c_f=0.08$, and the state targets are $\operatorname{diag}(\vartheta-2,\vartheta+1)$, so that $D=I_2$ and $S=\operatorname{diag}(\vartheta-1,\vartheta+2)$. \textbf{(a)} Eigenvalues of the shifted generator $K-0.04I_4$: imaginary pairs meet at nonzero frequencies when $\vartheta=-23/64$ and become a complex quartet for larger $\vartheta$. \textbf{(b)} At $T=1$ the determinant of the backward projection of the terminal graph $p(T)=\nu(T)$ is positive on both sides of the collision, and an energy bound proves invertibility throughout the horizon. \textbf{(c)} The first horizon at which the projection becomes singular: before the collision it is finite and grows as $\vartheta$ approaches $-23/64$, and after it no failure occurs for $T\le200$.}
\label{fig:md-collision}
\end{figure}

Two state variables already allow a richer spectral change. In the two-state example of SI Appendix, Section~\ref{sec:md-si}, which depends on a parameter $\vartheta$ that shifts the state targets, two imaginary pairs of the shifted matrix $K-c_fI/2$ meet away from zero at $\vartheta_*=-23/64$ and form a complex quartet, a Krein collision \cite{MeyerHallOffin2009} (Fig.~\ref{fig:md-collision}). At the horizon $T=1$ the finite-horizon equilibrium is unique on both sides of the collision, but the collision changes what happens at long horizons. Before it the spectrum is elliptic, and the backward projection of the terminal graph becomes singular at isolated horizons, classical conjugate points, the first of which falls from about $28$ to about $7$ as $\vartheta$ falls from $-0.37$ to $-1/2$ and grows roughly like $(\vartheta_*-\vartheta)^{-1/2}$ as $\vartheta$ approaches $\vartheta_*$. After it the quartet is hyperbolic and the stable graph of Proposition~\ref{prop:md-main-graph} exists; the backward-propagated terminal plane converges to that graph whenever it is transverse to the unstable subspace, so failures can occur only at bounded horizons, and we find none up to $T=200$. Spectral change and failure of the boundary problem are therefore distinct events, and here the collision removes failures rather than causing them.

The Krein collision requires a drift that is not a gradient. Write $A_*=A+c_fI/2$ and suppose that $D^{-1}A$, and hence $D^{-1}A_*$, is symmetric, so that the mean drift $A_*\nu$ is the gradient of $\tfrac12\nu^TD^{-1}A_*\nu$ in the metric defined by $D^{-1}$. The shear $p\mapsto p-D^{-1}A_*\nu$, which is symplectic because $D^{-1}A_*$ is symmetric, then removes the drift and takes $K-c_fI/2$ to
\begin{equation}
\label{eq:gradient-shear}
\begin{pmatrix}0&-N\\-D&0\end{pmatrix},
\qquad N=S+A_*^TD^{-1}A_*,
\end{equation}
so the eigenvalues of $K$ are $c_f/2\pm\sqrt{\varpi_j}$, where $\varpi_1,\dots,\varpi_n$ are the eigenvalues of the symmetric matrix $D^{1/2}ND^{1/2}$. They are real or lie on the symmetry line, so imaginary pairs cannot leave the line as a complex quartet, no Krein collision can occur, and the modes on the stable graph do not oscillate. The graph exists exactly when $N\succ0$, and it has an explicit form (SI Appendix, Section~\ref{sec:md-si}). The drift of the two-state example is a pure rotation. In the other direction, Alvarez and Argente note that one can construct a two-dimensional example in which their matrix $E$, which is $N$ with the discounted shift and $c_f=0$, is positive definite and yet no admissible invariant subspace exists \cite{AlvarezArgente2026}; with $D\succ0$, such an example must have a drift that is not a gradient. Thus, the stationary spectrum does not decide finite-horizon solvability, and a matrix inequality does not decide infinite-horizon existence.

\section{Macroeconomics I: what the economist observes}
\label{sec:lqecon}

The model separates population dynamics from individual adjustment, and this separation explains persistence, the information carried by different data, and the gap between the equilibrium and a planner's allocation.

\subsection*{Persistence along a stable graph}
To study stationary adjustment, consider an invariant line of the aggregate flow with eigenvalue $\lambda_-<0$; this is a construction separate from the finite-horizon boundary problem. Along the line, $\nu(t)=e^{\lambda_-t}\nu(0)$, so the observed mean contracts while the full state--costate flow rescales area at the rate $c_f$, and after removal of the common factor $e^{c_ft/2}$, contraction along one eigendirection is balanced by expansion along the other.

Equation~(\ref{eq:lq-scalar-eigenvalues}) gives transparent comparative statics. Suppose $d_*>0$, $q_*>0$, and $1+c_h>0$. A reduction in $c_\ell$ moves the state target toward the population mean and raises $\lambda_-$, so mean reversion becomes slower as long as the line remains stable, whereas a reduction in $c_h$ increases the mean-action response to $p$, which raises $d_*$ and lowers $\lambda_-$, so mean reversion becomes faster. For $c_f=c_b=0$ these are the opposite effects of state and action complementarity found by Alvarez and Argente \cite{AlvarezArgente2026}.

In several dimensions, the trace of the mean flow on the graph, which is its volume growth rate, equals $n$ times the center of symmetry minus the summed distance of the stable eigenvalues from the symmetry line (SI Appendix, Section~\ref{sec:md-si}), so persistence measured by volume, as in the volume result of ref.~\cite{AlvarezArgente2026}, is ordered by that distance. Individual eigenvalues need not move together, as the two-dimensional example of Alvarez and Argente \cite{AlvarezArgente2026} shows, but in the gradient case~\eqref{eq:gradient-shear} each eigenvalue on the graph is $c_f/2-\sqrt{\varpi_j}$. With $D$ fixed and the graph existing at both parameter values, every $\varpi_j$ rises with $S$ in the Loewner order, so a smaller effective state weight, in that order, slows every mode, which extends their mode-by-mode result to $c_f\neq0$; for a scalar drift matrix $A_*=a_*I$, the $\varpi_j$ are $a_*^2$ plus the eigenvalues of $D^{1/2}SD^{1/2}$, which for $S\succeq0$ also rise with $D$, so a larger $D$ speeds every mode, which extends their Proposition~13, and \eqref{eq:lq-scalar-eigenvalues} is the case $n=1$.

\subsection*{What individual and aggregate data reveal}
For the deviation $\tilde{x}=x-\nu$, the optimal dynamics are
\begin{equation}
\label{eq:lq-split}
d\tilde{x}=\left(A-\frac{B^2}{R}P_t\right)\tilde{x}\,dt+\sigma\,dW,
\qquad
\dot\nu=(A+c_f)\nu-d_*p.
\end{equation}
Demeaning removes the population couplings from the individual dynamics, so that, conditional on the individual parameters, deviation data alone cannot identify the couplings, an analogue, noted by Alvarez and Argente \cite{AlvarezArgente2026}, of the missing-intercept problem. Aggregate data supply different information: with $A$ and $c_f$ known, for example, one stationary decay rate identifies the combination $d_*q_*$ through \eqref{eq:lq-scalar-eigenvalues}, but it cannot separate all the couplings; finite-horizon paths and known terminal costs can supply additional restrictions (SI Appendix, Section~\ref{sec:S-identification}). The adjoint structure explains the stationary ambiguity: the costate is not observed, and rescaling it, $p\mapsto cp$ with $c>0$, multiplies the symplectic form by $c$, maps $(q_*,d_*)$ to $(cq_*,d_*/c)$, and leaves the mean path and the mean action on the stationary graph unchanged. In the plane of the target coefficients the orbits of this rescaling are the rays from $(c_\ell,c_h)=(-1,-1)$, which appear as half-life contours in ref.~\cite{QELQMFG}, and only its invariant $d_*q_*$ is identified from a stationary path (SI Appendix, Section~\ref{sec:S-identification}).

Idiosyncratic noise changes the dispersion of $\tilde{x}$, but it enters neither the aggregate system nor the individual Riccati equation: the optimal feedback is the same as it would be with no noise at all, which is what certainty equivalence means in the present model; couplings through higher moments of the distribution can break it (SI Appendix, Section~\ref{sec:md-si}). The individual stochastic costate still has a martingale term, with coefficient $\sigma P_t$, but this coefficient does not change the drift equations above. Common noise, in contrast, makes the aggregate path stochastic; for symmetric Poisson common jumps the aggregate Riccati equation is unchanged \cite{AlvarezArgente2026}, and other forms of common noise, and nonlinear couplings, require a different existence argument (SI Appendix, Section~\ref{sec:S-identification}).

\subsection*{The planner internalizes population effects}
A utilitarian planner chooses the controls of the whole population. The mean and deviation parts of the objective separate, so the planner's mean costate $p^{\mathrm{pl}}$ and the mean state satisfy \eqref{eq:lq-2n-system} with the costate drift $-A$ replaced by $-(A+c_f)$, $q_*$ by $Q(1+c_\ell)^2$, $d_*$ by $(B+c_b)^2/[R(1+c_h)^2]$, and $G(1+c_g)$ by $G(1+c_g)^2$. An individual agent holds the population averages fixed, whereas the planner accounts for their effects on both costs and dynamics: the squared targets change the social cost weights, $c_f$ enters the planner's costate drift, and $c_b$ its control gain. The planner's mean state--costate matrix has trace zero, as an ordinary undiscounted control problem requires, for every value of the interaction coefficients, and the comparison shows precisely how equilibrium and social planning assign different roles to the costate.

\subsection*{Relation to Alvarez and Argente}
Alvarez and Argente \cite{AlvarezArgente2026} study the discounted, infinite-horizon, multidimensional game without drift spillovers, and refs.~\cite{QELQMFG,QELQMFGExt} work through their examples; SI Appendix, Sections~\ref{sec:S-planner}, \ref{sec:S-identification}, and~\ref{sec:md-si} compare their results with ours in detail. Their extension to couplings through higher moments, in which one costate faces several forward moments, marks where reciprocity ends (SI Appendix, Section~\ref{sec:md-si}).

\section{Macroeconomics II: plans that control the costate}
\label{sec:plans}

A Stackelberg leader and a Ramsey planner can set an adjoint variable; an individual mean field agent cannot. We consider a Stackelberg duopoly leader and the Lucas--Stokey optimal-taxation planner \cite{LucasStokey1983}, for which the standard macroeconomic solutions \cite{LjungqvistSargent2018,QEStackelberg,QEOptTax} proceed in three steps, each with a geometric interpretation. First, one promotes a forward-looking variable to a state variable: the follower's decision in the duopoly, or government debt scaled by marginal utility, $x_t = u_c(s^t)\,b_t$, in the Ramsey problem. This choice of state vector adjoins a forward-looking, costate-like variable to the natural state, which plays the role of the cotangent lift. Second, one separates the continuation problem from the time-$0$ problem, and the latter prescribes the initial costate: $\chi_0=0$ for the Stackelberg leader, whose promoted variable is free, and a multiplier pinned by inherited debt for the Ramsey planner. Third, one examines re-optimization: since the costate is not a function of the natural state alone, re-optimization resets the costate, which makes the original plan time inconsistent \cite{KydlandPrescott1977}. In this section the costate is $\chi$, minus the marginal value of the promoted variable; Arrow--Debreu prices, the implementability multiplier, and marginal utility are costate-like objects that play the same role in the Ramsey problem.

\subsection*{The follower's Euler equation is a conformally symplectic map}
In the duopoly, the follower's first-order conditions define a conformally symplectic map whose Euler equation factors as $(1-\delta_1 \mathsf L)(1-\delta_2 \mathsf L)$ in the lag operator $\mathsf L$, with
\begin{equation}
\label{eq:stack-reciprocal}
\delta_1\delta_2 = \beta^{-1}, \qquad 0 < \delta_1 < \tfrac{1}{\sqrt\beta} < \delta_2,
\end{equation}
a reciprocal pair about $\beta^{-1/2}$, which is the discrete-time form of $\lambda\mapsto\rho-\lambda$ \cite{OhsawaBlochLeok2011}. The rational-expectations solution selects the stable root, a Lagrangian subspace of that map, and the resulting rule combines feedback on the forward state with feedforward on expected future forcing.

Write the leader's state as $y = (z,x)$, where $z$ is the natural state and $x$ the promoted forward-looking variable, and partition $P$ conformably, with $P_{22}\succ0$. Maximizing the leader's continuation value $v(y) = -y^{T}Py$ over the free initial value $x_0$ gives $\chi_0 = 0$, where $\chi_t \equiv -\partial v/\partial x = 2P_{22}(x_t - \hat x_t)$ and $\hat x_t \equiv -P_{22}^{-1}P_{21}z_t$ is the plan with zero costate. The cost of carrying a costate has a closed form: with $w(z) = \max_x v(z,x)$ the re-optimized value, for every $t \geq 0$,
\begin{equation}
\label{eq:ti-gap}
w(z_t) - v(y_t) = (x_t - \hat x_t)^{T}P_{22}(x_t - \hat x_t) = \tfrac14\,\chi_t^{T}P_{22}^{-1}\chi_t \;\ge\; 0,
\end{equation}
with equality if and only if $\chi_t = 0$. Thus, the gain from re-optimizing at $t$ equals the quadratic costate norm in \eqref{eq:ti-gap}. A Type~III problem constrains the adjoint at only one endpoint, and the flow does not propagate that constraint, so at later dates the original plan carries a nonzero costate that records its promises, and a planner who re-optimizes discards that information. In this sense, commitment is the decision not to reset the adjoint variable, and the memory in a Stackelberg plan is the costate expressed in base coordinates as a distributed lag.

\subsection*{Tax smoothing is a conservation law}
In the Lucas--Stokey economy, the household's optimality conditions are $1 - \tau_t = u_\ell/u_c$ and $q_t^0(s^t) = \beta^t\pi_t(s^t)\,u_c(s^t)/u_c(s^0)$, so the Arrow--Debreu price system is a costate-like object that transports and discounts marginal utility. The primal approach eliminates prices and taxes, leaving a single implementability constraint; this eliminates the adjoint by pairing prices with quantities and evaluating the resulting condition at time $0$ against inherited debt. We promote $x_t = u_c b_t$ to a state and attach the multiplier $\Phi_1$ to the continuation implementability constraint; the first-order and envelope conditions then give
\begin{equation}
\label{eq:ramsey-const}
V_x(x',s') = V_x(x,s) = \Phi_1 \quad\text{for every successor state } s'.
\end{equation}
Here $V_x=-\chi$ is minus the planner's costate, and the implementability multiplier is the shadow price of inherited liabilities, and it is constant across states and, from date $1$ onward, across time. Equation~(\ref{eq:ramsey-const}) is the discrete stochastic form of \eqref{eq:qcl}: holding the period allocation fixed, a variation of the promoted state satisfies $\delta x=\beta\,\E[\delta x'\mid s]$, optimality requires $\beta\,\E[V_x(x',s')\,\delta x'\mid s]=V_x(x,s)\,\delta x$, which is the conserved pairing, and with complete markets $\delta x'(s')$ is unrestricted across successor states, which forces \eqref{eq:ramsey-const}. Thus, tax smoothing is a conservation law for the implementability multiplier; tax rates still vary with the current shock, but not with the history of shocks.

Reduction by this conserved quantity gives the model's ``state-variable degeneracy,'' in which the promoted state becomes a function of the current shock alone, much as a first integral reduces a Hamiltonian system. Time inconsistency arises for the same reason as in the Stackelberg case: the time-$0$ condition includes an extra term involving the inherited debt $b_0$, so the multiplier is chosen at $t = 0$ and inherited thereafter.

\subsection*{Incomplete markets give a martingale law}
We now remove the state-contingent securities and retain one risk-free bond \cite{AMSS2002}. The planner can no longer equate $V_x$ across successor states: measurability restricts the variations to the marketable direction $\delta x'(s)=u_c(s)\,\delta b'$, and the same pairing turns \eqref{eq:ramsey-const} into
\begin{equation}
\label{eq:amss-martingale}
V_x(x_-,s_-) = \sum_s \check{\mathcal P}(s\mid s_-)\,V_x\bigl(x(s),s\bigr),
\qquad
\check{\mathcal P}(s\mid s_-) \equiv \mathcal P(s\mid s_-)\,\frac{u_c(s)}{\sum_{\tilde s}\mathcal P(\tilde s\mid s_-)\,u_c(\tilde s)},
\end{equation}
i.e., the Ramsey multiplier is a martingale under the adjusted version $\check{\mathcal P}$ of the transition matrix $\mathcal P$. This matrix has a direct pricing interpretation: dividing the competitive Arrow prices $q(s\mid s_-) = \beta\mathcal P(s\mid s_-)u_c(s)/u_c(s_-)$ by the bond price gives exactly $\check{\mathcal P}$, the risk-neutral pricing measure, whose density relative to the physical measure is the normalized marginal utility $u_c$, a costate-like price of the household. Thus, the household's marginal utility generates the measure under which the planner's costate is a martingale, and market completeness decides whether the conservation law holds on each path or only in conditional expectation. The multipliers on the measurability constraints play the role of the BSDE integrand $Z_t$ in \eqref{eq:bsde}. Without a first integral, the state-variable degeneracy disappears, both the promised value and the shock are needed to describe the state, and in the cases studied in ref.~\cite{AMSS2002} tax rates acquire a random-walk-like component, which connects the loss of the first integral to Barro's result \cite{Barro1979}.

\subsection*{Contracts use the martingale term as an instrument}
A continuous-time principal--agent contract \cite{Sannikov2008} gives the remaining case. The agent's continuation value $W_t$ is a promoted state variable, and its promise-keeping equation is $dW_t = r(W_t - u(c_t) + h(a_t))\,dt + r\,Y_t(dX_t - a_t\,dt)$, where the sensitivity $Y_t$ is a martingale integrand. In \eqref{eq:bsde}, this integrand enforces adaptedness, and incomplete markets also require it in the planner's problem; by contrast, the principal uses $Y_t$ as an instrument. Incentive compatibility holds exactly when the agent's effort maximizes $Y_t a - h(a)$, so an interior contract sets $Y_t = h'(a_t)$.

Table~\ref{tab:costate} compares these cases. In the MFG, the costate is an equilibrium object that no individual chooses, and the equilibrium is time consistent, whereas the plans are time inconsistent; thus, in these problems, time inconsistency arises from control over an adjoint variable.

\begin{table}[t]
\centering
\caption{Economic applications classified by control over the adjoint variable.}
\begin{tabular}{lll}
\toprule
\textbf{Control of the costate} & \textbf{Setting} & \textbf{Consequence}\\
\midrule
No individual controls it & mean field game & time consistency\\
The initial costate is set & Stackelberg, Ramsey & time inconsistency, \eqref{eq:ti-gap}\\
Markets restrict the costate & incomplete markets \cite{AMSS2002} & constant $\to$ martingale\\
The martingale term is designed & contracts \cite{Sannikov2008} & incentives priced by $Y_t$\\
\bottomrule
\end{tabular}
\label{tab:costate}
\end{table}

\section{Macroeconomics III: recursive utility and the contact lift}
\label{sec:recursive}

The preceding constructions use a Hamiltonian $H(x,p)$ on $\Cot \mathcal{M}$. With Epstein--Zin recursive utility \cite{EpsteinZin1989,DuffieEpstein1992}, the Hamiltonian also depends on the value. Achdou and Tang \cite{AchdouTang2026} develop and analyze finite-difference methods for a heterogeneous-agent economy with a borrowing limit and Poisson income switching; their utility aggregator separates risk aversion $\gamma$ from the elasticity of intertemporal substitution $\psi$, and they define $\theta = (1-\psi^{-1})/(1-\gamma)$, which enters the value equation below through the coefficient $\rho/\theta$, and CRRA utility is the special case $\theta = 1$.

The stationary HJB equation is $\tfrac{\rho}{\theta}v_j = H(x,y_j,v_j,Dv_j) + \kappa_j(v_{\bar\jmath} - v_j)$, with Poisson intensities $\kappa_j$, where $H$ maximizes the sum of the modified aggregator $f+\tfrac{\rho}{\theta}v$, with $f$ the utility aggregator, and the drift contribution, so that the value $v_j$ is itself an argument of the Hamiltonian. The geometry therefore extends to the $1$-jet bundle $J^1(\mathcal{M}) = \Cot \mathcal{M}\times\R$, with contact form $\eta = dv - p\cdot dx$, and the characteristics form a contact Hamiltonian flow,
\begin{equation}
\label{eq:contact-char}
\dot x = H_p, \qquad
\dot p = -H_x + \Bigl(\tfrac{\rho}{\theta} - H_v\Bigr)p, \qquad
\dot v = p\cdot H_p,
\end{equation}
which modifies the classical costate law by the \emph{state-dependent effective discount rate} $r_{\rm eff} = \tfrac{\rho}{\theta} - H_v$. We write \eqref{eq:contact-char} for a single income state; Poisson switching adds $\kappa_j$ to $r_{\rm eff}$ and the source $-\kappa_j\partial_xv_{\bar\jmath}$ to $\dot p$, and since $\kappa_j\ge0$ it only strengthens the bounds below. The contact pairing is $\eta(\xi) = \delta v - p\cdot\delta x$, the variation of the value function at a fixed base point, and its discounted form is conserved, $\exp(-\int_0^t r_{\rm eff})\,\eta(\xi) = \text{const}$. Thus, an Epstein--Zin agent discounts at a rate that depends on the agent's own continuation value.

This extends the pairing laws of Section~\ref{sec:variational} from constant rates to the state-dependent factor $\exp\left(-\int_0^t r_{\rm eff}\right)$. A uniform positive lower bound on $r_{\rm eff}$ makes the equation strictly proper, the structural condition behind a comparison principle, and under the maintained assumptions of ref.~\cite{AchdouTang2026}, $\gamma>1$ and $0<\psi<1$, which make $\theta$ positive, the sign of $H_v$ gives a one-sided guarantee:
\begin{equation}
\label{eq:theta-gammapsi}
\theta > 1 \iff \gamma\psi < 1 \iff \text{preference for \emph{late} resolution of uncertainty} \iff H_v < 0.
\end{equation}
For $\theta\ge1$, which includes late resolution and CRRA utility, $H_v\le0$ makes the equation proper, and ref.~\cite{AchdouTang2026}, building on its authors' earlier work, states a comparison principle and a unique constrained viscosity solution; in the present language $r_{\rm eff}\ge\rho/\theta>0$, so the contact flow is dissipative. A preference for early resolution ($H_v > 0$) removes this uniform guarantee: the flow is anti-dissipative wherever $H_v$ exceeds $\rho/\theta$, comparison may fail, and uniqueness remains open \cite{AchdouTang2026}.

The adjoint construction does not determine these sign conditions. The well-posedness results use monotonicity in Section~\ref{sec:variational}, a terminal-graph condition and an eigenvalue count in Section~\ref{sec:lqgeom}, and properness here; the adjoint structure identifies the relevant equations and pairings, but it does not by itself establish existence.

The FPK equation retains its form, since the generator of the optimally controlled process depends on the value only through the policy, as in the classical case, and its formal adjoint still governs the population density. Recursive utility changes how the agent prices the future, while mass transport continues to follow the controlled process.

The standard computational method of heterogeneous-agent macroeconomics \cite{AHLLM2022,AchdouTang2026} implements this adjoint relation directly. A monotone upwind discretization of the value equation gives a sparse transport-generator matrix $\mathbf{A}$, and the stationary distribution solves the transposed system $\mathbf{A}^{T}\mathbf{g} = 0$, which is the exact adjoint of the discrete transport operator, so discretizing and adjoining commute. Upwinding also makes $\mathbf{A}$, after removal of the discount term, a Markov-chain generator, so the method conserves mass exactly and the computed $\mathbf{g}$ is a nonnegative probability vector; the monotonicity needed for convergence of the value scheme thus also ensures nonnegativity of the density. The ordinary transpose is the correct adjoint because a uniform grid makes the mass matrix of Section~\ref{sec:discretization} trivial; a nonuniform grid requires its cell-width weights.

\section{Discussion}
\label{sec:discussion}

A single adjoint structure links forward evolution to backward information across these settings, and the pairing determines the adjoint: a matrix transpose in finite dimensions and integration by parts in infinite dimensions. In the basic adjoint pair, the Hamiltonian is linear in the adjoint variable, so the flow is a cotangent lift and \eqref{eq:qcl} is the preservation of the Liouville form $p\,dx$; among Hamiltonians smooth on all of $\Cot\mathcal{M}$, including the zero section, this property characterizes the class, since the Lie derivative of $p\,dx$ along the Hamiltonian vector field is $d(\langle p,\nabla_pH\rangle-H)$, which vanishes exactly when $H$ is linear in $p$ up to an additive constant. The other settings are the ways of leaving this class: a running cost, an optimal feedback, or a population coupling keeps the flow symplectic but turns conservation into a balance law; discounting and drift spillovers rescale a symplectic form at a constant rate; and recursive utility makes the Hamiltonian depend on the value, which moves the geometry to the jet bundle and replaces the pairing by the contact form.

Deep learning solvers for heterogeneous-agent master equations \cite{GuLauriereMerkelPayne2024} and score-based diffusion models \cite{SongEtAl2021} can be interpreted through the same pairing, and the LQ game, whose mixed state--measure derivative is explicit, supplies an exact benchmark for the former (SI Appendix, Section~\ref{sec:S-field}).

Economics gives the adjoint variable a concrete role: a costate can represent a price, a promise, or a memory of past commitments, and Table~\ref{tab:costate} records who controls it. In the LQ game, terminal data select a time-dependent Lagrangian graph whose projection must remain nonsingular, and stationary spectral geometry explains persistence without replacing this check; spectral collisions are distinct from failures of the boundary problem, and in our example they remove them; a drift that is not a gradient is needed for oscillating modes on the stable graph and for Krein collisions; and on an infinite horizon, whether the discount threshold separates an eigenvalue pair, which depends on how far a spillover moves the center relative to the spread of the pair, decides between uniqueness, indeterminacy, and nonexistence.

The practical design rule is to make the backward computation the cotangent lift of the forward computation under the correct pairing, or equivalently to keep the generating function of the one-step map linear in the adjoint variable. This gives sensitivities and likelihood gradients that are exact for the discrete model, and with monotone upwinding it also gives mass conservation and nonnegative distributions. For diffusion sampling, the corresponding weighted transpose gives the exact reversal of the discrete kernel, and in the reduced LQ game a conformally symplectic step preserves the scaled pairing and the equilibrium spectral structure. These exact discrete identities coexist with approximation error in the continuous trajectory. Our LQ results concern reciprocal affine interactions with a scalar drift spillover and without common noise: the finite-horizon results use terminal data, the stationary results use the spectral pairing, and SI Appendix, Section~\ref{sec:S-infinite} counts infinite-horizon equilibria. Nonlinear couplings, general common noise, matrix-valued drift spillovers, and vector interactions that are not reciprocal lie outside their scope.

\section*{Data, materials, and software availability}

The accompanying Python scripts reproduce the scalar and vector LQ figures and numerical checks. The SI Appendix gives the filenames, parameters, and verification procedures, and it distinguishes reduced integration from analytic density reconstruction.

\section*{Acknowledgments}

M.L.~was supported in part by the National Science Foundation under Grants CCF-2112665 and DMS-2307801, and by the Air Force Office of Scientific Research under Grant FA9550-23-1-0279. B.K.T.~was supported by the National Science Foundation under Grant DMS-2609213.

\clearpage
\setcounter{section}{0}
\setcounter{equation}{0}
\setcounter{figure}{0}
\setcounter{table}{0}
\setcounter{theorem}{0}
\renewcommand{\thesection}{S\arabic{section}}
\renewcommand{\theequation}{S\arabic{equation}}
\renewcommand{\thefigure}{S\arabic{figure}}
\renewcommand{\thetable}{S\arabic{table}}
\renewcommand{\thetheorem}{S\arabic{theorem}}
\renewcommand{\theHsection}{S\arabic{section}}
\renewcommand{\theHequation}{S\arabic{equation}}
\renewcommand{\theHfigure}{S\arabic{figure}}
\renewcommand{\theHtable}{S\arabic{table}}
\renewcommand{\theHtheorem}{S\arabic{theorem}}

\part*{SI Appendix}

This appendix develops the scalar and vector applications of the main text. Sections~\ref{sec:S-reduction}--\ref{sec:S-discount} give the scalar reduction, the finite-horizon equilibrium conditions, persistence and spectral thresholds, the planner comparison, identification, the numerical method, and the discounted extension, and Section~\ref{sec:md-si} derives the vector mean equations, proves the stabilizing-graph proposition of the main text, and presents a coupled two-state example in which a spectral collision removes failures of the finite-horizon equilibrium. Section~\ref{sec:md-si} also shows that a symplectic shear removes a gradient drift and relates the reduction to the discounted infinite-horizon game of Alvarez and Argente \cite{AlvarezArgente2026}, whose proposition and equation numbers refer to the October 2026 draft. Section~\ref{sec:S-infinite} counts the equilibria of the discounted infinite-horizon game when the mean-state drift spillover moves the center of the spectral pairing away from the discount threshold, and Section~\ref{sec:S-field} collects supplements to Sections~\ref{sec:transport}--\ref{sec:discretization} of the main text. Both applications use affine couplings without common noise, so their existence arguments are separate from the published common-noise theory. All costs use the minimization convention, so that $u$ is a cost-to-go and $u_x$ is a marginal cost.

\section{Exact reduction and reconstruction}
\label{sec:S-reduction}

\subsection*{Model and scope}
The application follows the mean field game of controls of Li, Mou, Wu, and Zhou \cite{LiMouWuZhou2023}, specialized to affine coupling functions and without common noise. The existence argument below is specific to this affine model and does not invoke their theorem for bounded nonlinear couplings with common noise.

Let $T<\infty$, assume $Q,G\geq0$, $R>0$, and $1+c_h\ne0$, and let all coefficients be constant and real. Let $x_0$ have a finite second moment and be independent of the Brownian motion $W$. Each agent takes the deterministic mean paths $\nu$ and $\mu$ as given and chooses a square-integrable adapted action $\alpha$, with state and cost
\begin{equation}
\label{eq:S-model}
\begin{aligned}
dx_t&=(Ax_t+B\alpha_t+c_f\nu_t+c_b\mu_t)\,dt+\sigma\,dW_t,\\
J(\alpha;\nu,\mu)&=\frac12\E\left[\int_0^T\left\{Q(x_t+c_\ell\nu_t)^2
 +R(\alpha_t+c_h\mu_t)^2\right\}dt
 +G(x_T+c_g\nu_T)^2\right].
\end{aligned}
\end{equation}
Equilibrium requires $\nu_t=\E[x_t]$ and $\mu_t=\E[\alpha_t^*]$. The mean state shifts the state target and the drift, and the mean action shifts the action target and the drift, so there are four distinct channels of interaction. We set
\begin{equation}
\label{eq:S-coefficients}
e=\frac{B^2}{R},\qquad a=A+c_f,\qquad
 d_*=\frac{B(B+c_b)}{R(1+c_h)},\qquad
 q_*=Q(1+c_\ell),\qquad g_T=G(1+c_g).
\end{equation}
Note that the signs of $d_*$, $q_*$, and $g_T$ need not be positive under the basic assumptions; the individual problem remains convex because its weights are $Q$, $R$, and $G$, while the aggregate coefficients include the agents' interactions.

\subsection*{From individual optimality to two aggregate equations}
For fixed mean paths, put $F_t=c_f\nu_t+(c_b-Bc_h)\mu_t$. The Hamilton--Jacobi--Bellman equation is
\begin{equation}
\label{eq:S-hjb}
u_t+(Ax+F_t)u_x-\frac e2u_x^2
 +\frac Q2(x+c_\ell\nu_t)^2+\frac{\sigma^2}{2}u_{xx}=0,
\qquad u(T,x)=\frac G2(x+c_g\nu_T)^2,
\end{equation}
and the strict convexity of the action cost gives the unique minimizing feedback
\begin{equation}
\label{eq:S-feedback}
\alpha_t^*(x)=-\frac BRu_x(t,x)-c_h\mu_t.
\end{equation}
Substituting the quadratic form $u(t,x)=\tfrac12P_tx^2+\varphi_tx+r_t$ into \eqref{eq:S-hjb} gives
\begin{equation}
\label{eq:S-individual}
\begin{aligned}
\dot P_t&=-2AP_t+eP_t^2-Q, &P_T&=G,\\
\dot\varphi_t&=-(A-eP_t)\varphi_t-P_tF_t-Qc_\ell\nu_t,
 &\varphi_T&=Gc_g\nu_T,\\
\dot r_t&=-F_t\varphi_t+\frac e2\varphi_t^2
 -\frac Q2c_\ell^2\nu_t^2-\frac{\sigma^2}{2}P_t,
 &r_T&=\frac G2c_g^2\nu_T^2.
\end{aligned}
\end{equation}
The first equation has a finite nonnegative solution on every finite horizon, since in reversed time the right-hand side equals $Q\geq0$ at $P=0$ and is dominated for large positive $P$ by its quadratic term $-eP^2$ (when $e=0$ the equation is linear), which rules out a finite-time escape from the nonnegative half-line.

We define the mean marginal cost by
\begin{equation}
\label{eq:S-momentum}
p_t=\E[u_x(t,x_t)]=P_t\nu_t+\varphi_t.
\end{equation}
Averaging \eqref{eq:S-feedback} gives $(1+c_h)\mu_t=-(B/R)p_t$, and the stochastic maximum principle gives
\[
du_x(t,x_t)=-\bigl[Au_x(t,x_t)+Q(x_t+c_\ell\nu_t)\bigr]dt
 +\sigma P_t\,dW_t,
\]
whose martingale term has zero mean. The two averaging identities therefore close exactly,
\begin{equation}
\label{eq:S-aggregate}
\dot Y_t=KY_t,\qquad
Y_t=\begin{bmatrix}p_t\\\nu_t\end{bmatrix},\qquad
K=\begin{bmatrix}-A&-q_*\\-d_*&a\end{bmatrix},\qquad
\nu_0=\E[x_0],\quad p_T=g_T\nu_T,
\end{equation}
and no approximation of the distribution enters this reduction; note that the individual Riccati coefficient $P_t$ also drops out of $K$.

Conversely, any solution of \eqref{eq:S-aggregate} reconstructs an equilibrium. Setting
\begin{equation}
\label{eq:S-reconstruction}
\mu_t=-\frac{B}{R(1+c_h)}p_t,\qquad
\varphi_t=p_t-P_t\nu_t,\qquad
\alpha_t^*(x)=\mu_t-\frac BRP_t(x-\nu_t),
\end{equation}
these quantities satisfy \eqref{eq:S-individual} and \eqref{eq:S-feedback}, and the centered state $z_t=x_t-\nu_t$ (written $\tilde x$ in the main text) obeys
\begin{equation}
\label{eq:S-deviation}
dz_t=(A-eP_t)z_t\,dt+\sigma\,dW_t,\qquad \E[z_t]=0,
\end{equation}
so the reconstructed state and action have the required means. The remaining scalar equation for $r_t$ reconstructs the value level, and convexity verifies optimality for the fixed mean paths. This reconstruction also proves uniqueness of the equilibrium whenever the aggregate boundary-value problem has a unique solution.

The value equation and the population equation retain the adjoint relation of the main text. For the optimal drift $v_t(x)$, the backward generator is $v_t\partial_x+\tfrac12\sigma^2\partial_{xx}$ and its formal adjoint is $-\partial_x(v_t\,\cdot)+\tfrac12\sigma^2\partial_{xx}$, an identity that integration by parts proves whenever the boundary terms vanish. The two-variable reduction makes one consequence of that relation explicit.

\section{Pairing, spectrum, and equilibrium graphs}
\label{sec:S-geometry}

\subsection*{The aggregate pairing}
We use the fixed matrix
\[
\J=\begin{bmatrix}0&-1\\1&0\end{bmatrix},\qquad
\omega(\delta Y_1,\delta Y_2)=\delta Y_1^T\J\delta Y_2,
\]
where each $\delta Y_i$ solves the variation equation $\delta\dot Y_i=K\delta Y_i$. Direct multiplication gives
\begin{equation}
\label{eq:S-conformal}
K^T\J+\J K=c_f\J,\qquad
\frac{d}{dt}\omega(\delta Y_1,\delta Y_2)=c_f\omega(\delta Y_1,\delta Y_2),
\end{equation}
so $e^{-c_ft}\omega$ is constant, and the mean-state drift coupling sets the rate of area growth in the $(p,\nu)$ plane. Let $M=K-\tfrac12c_fI_2$. Then $M^T\J+\J M=0$, so the shifted system is Hamiltonian, with quadratic Hamiltonian
\[
-\frac12Y^T\J MY
 =-\frac{d_*}{2}p^2+\left(A+\frac{c_f}{2}\right)p\nu+\frac{q_*}{2}\nu^2,
\]
and the eigenvalues of $K$ are
\begin{equation}
\label{eq:S-spectrum}
\lambda_\pm=\frac{c_f}{2}\pm\sqrt{\Delta},\qquad
\Delta=\left(A+\frac{c_f}{2}\right)^2+d_*q_*.
\end{equation}
For $\Delta<0$ the square root is imaginary, and in every case the spectrum pairs about $c_f/2$.

It should be noted that every real two-dimensional matrix satisfies the pairing identity with its trace in place of $c_f$; the economic content here is the identification of that trace with one specific interaction channel. The identity also supplies an exact check for a numerical method, but it does not establish a potential for the full game or identify the decentralized equilibrium with a social optimum.

\subsection*{The finite-horizon graph criterion}
The terminal condition in \eqref{eq:S-aggregate} defines a line whose backward image is spanned by
\begin{equation}
\label{eq:S-terminal-vector}
w(t)=e^{(t-T)K}\begin{bmatrix}g_T\\1\end{bmatrix}.
\end{equation}
Since the matrix exponential is invertible, $w(t)$ never vanishes, and where $w_2(t)\ne0$ the line is a graph $p=s(t)\nu$ with
\begin{equation}
\label{eq:S-graph}
s(t)=\frac{w_1(t)}{w_2(t)},\qquad
\dot s=d_*s^2-(2A+c_f)s-q_*,\qquad s(T)=g_T.
\end{equation}
The graph is a one-dimensional Lagrangian subspace with generating function $\tfrac12s(t)\nu^2$.

\begin{proposition}[Boundary-value solvability and graph transversality]
\label{prop:S-transversality}
A finite graph over the mean state exists on all of $[0,T]$ if and only if $w_2(t)\ne0$ for every $t\in[0,T]$. A specified boundary-value problem \eqref{eq:S-aggregate} has a unique solution if and only if $w_2(0)\ne0$. In that case,
\begin{equation}
\label{eq:S-bvp}
Y_t=\frac{\nu_0}{w_2(0)}w(t).
\end{equation}
If $w_2(0)=0$, there is no solution for $\nu_0\ne0$, and for $\nu_0=0$ there is a one-parameter family of solutions.
\end{proposition}

\begin{proof}
Every solution of the linear system that satisfies the terminal condition is a scalar multiple of $w(t)$, and the initial condition requires that scalar times $w_2(0)$ to equal $\nu_0$, which gives the solvability statements. The graph criterion follows from the projection of the nonzero vector $w(t)$ onto its second coordinate.
\end{proof}

An interior graph pole does not, by itself, invalidate a path with a specified initial mean, since the path can pass through $\nu=0$ with $p\ne0$; at that time the graph fails to describe equilibria for arbitrary means. This distinction separates the existence of one boundary-value solution from the existence of a global decoupling field.

\begin{corollary}[A sufficient condition for every finite horizon]
\label{cor:S-positive}
If $q_*\geq0$, $d_*\geq0$, and $g_T\geq0$, then $w_2(t)>0$ throughout $[0,T]$, so the aggregate graph and the equilibrium exist uniquely for every finite horizon.
\end{corollary}

\begin{proof}
Set $\tau=T-t$. The matrix $-K=\left[\begin{smallmatrix}A&q_*\\d_*&-a\end{smallmatrix}\right]$ has nonnegative off-diagonal entries, so its exponential preserves the nonnegative quadrant (the standard Metzler-matrix argument), and applied to $(g_T,1)^T$ it gives nonnegative components. The second component then obeys $\partial_\tau w_2=d_*w_1-aw_2\geq-aw_2$ and starts at one, so $w_2\geq e^{-a\tau}>0$.
\end{proof}

Hyperbolicity is not a replacement for this criterion. For example, take $A=c_f=0$, $B=Q=R=1$, $c_b=c_h=0$, $c_\ell=-2$, and $G=0$, so that $K=\left[\begin{smallmatrix}0&1\\-1&0\end{smallmatrix}\right]$ and $w_2(t)=\cos(T-t)$. The shifted matrix has purely imaginary eigenvalues, and nevertheless at $T=\pi$ the specified boundary-value problem is unique because $w_2(0)=-1$, although its graph has an interior pole. Conversely, with $q_*=d_*=1$, $A=c_f=0$, and $g_T=-2$, the matrix is hyperbolic but $w_2(0)=0$ at $T=\operatorname{arctanh}(1/2)$; these data are compatible with $G=1$ and $c_g=-3$.

\subsection*{A reduced action and the mean derivative}
Define
\[
H_{\mathrm{ag}}(\nu,p)=a\nu p-\frac{d_*}{2}p^2+\frac{q_*}{2}\nu^2.
\]
The stationary paths of
\begin{equation}
\label{eq:S-reduced-action}
\int_0^T e^{-c_ft}\bigl[p\dot\nu-H_{\mathrm{ag}}(\nu,p)\bigr]dt
 -e^{-c_fT}\frac{g_T}{2}\nu_T^2
\end{equation}
with fixed $\nu_0$ satisfy \eqref{eq:S-aggregate}: variation in $p$ gives $\dot\nu=\partial_pH_{\mathrm{ag}}$, and variation in $\nu$ gives $\dot p=c_fp-\partial_\nu H_{\mathrm{ag}}$ together with the terminal condition. This action describes the reduced boundary-value system; it is not the utilitarian objective of Section~\ref{sec:S-planner}. On a finite graph, the generating function $V(t,\nu)=\tfrac12s(t)\nu^2$ solves
\[
V_t+H_{\mathrm{ag}}(\nu,V_\nu)-c_fV=0,
\qquad V(T,\nu)=\frac{g_T}{2}\nu^2.
\]
The individual marginal cost at the current population law $m$ is given by
\begin{equation}
\label{eq:S-mean-derivative}
U_x(t,x,m)=P_tx+\bigl(s(t)-P_t\bigr)\int z\,m(dz),
\end{equation}
so its derivative with respect to the mean is $s(t)-P_t$; equivalently, the Lions derivative of $U_x$, that is, the mixed derivative $\partial_x\partial_mU(t,x,m)(y)$, is the constant $s(t)-P_t$, which follows by lifting the mean to a square-integrable random variable, since the variation of its expectation is the expectation of the variation. The individual Riccati coefficient and the aggregate graph slope therefore answer different questions. The stationary discounted counterpart of $s-P$ is, up to sign, the cross coefficient $S_1=P-\bar\beta_2$ of the quadratic master-equation solution that Alvarez and Argente \cite{AlvarezArgente2026} construct (their equation~(23) and Proposition~16): their $P$ and $\bar\beta_2$ are the negatives of our stationary graph slope and individual coefficient, so $S_1=-(s_--P_\infty)$, where $s_-$ is the slope of the stable invariant line of the discounted generator $K_\rho$ of Section~\ref{sec:S-discount}.

\section{Persistence and spectral thresholds}
\label{sec:S-persistence}

A finite-horizon equilibrium generally combines both modes of $K$. The statements of this section concern an invariant eigenline, and they describe stationary aggregate adjustment, or the corresponding mode within a finite-horizon path, without replacing the terminal condition.

Assume $d_*>0$ and $\Delta>0$. The two invariant slopes are
\begin{equation}
\label{eq:S-stationary-slopes}
s_\pm=\frac{a-\lambda_\pm}{d_*}
 =\frac{A+c_f/2\mp\sqrt{\Delta}}{d_*},
\end{equation}
and on either line $\nu_t=e^{\lambda_\pm t}\nu_0$. The lower mode contracts in physical time exactly when $\lambda_-<0$, whereas stability of the shifted matrix refers to $\lambda_--c_f/2<0$; these are distinct conditions when $c_f\ne0$.

Suppose $Q>0$, $B>0$, $1+c_h>0$, and $B+c_b>0$. Then $d_*>0$, and
\begin{equation}
\label{eq:S-comparative}
\begin{aligned}
\frac{\partial\lambda_-}{\partial c_\ell}
 &=-\frac{d_*Q}{2\sqrt{\Delta}},
&\frac{\partial\lambda_-}{\partial d_*}
 &=-\frac{q_*}{2\sqrt{\Delta}},\\
\frac{\partial d_*}{\partial c_b}
 &=\frac{B}{R(1+c_h)},
&\frac{\partial d_*}{\partial c_h}
 &=-\frac{B(B+c_b)}{R(1+c_h)^2},\\
\frac{\partial\lambda_-}{\partial c_f}
 &=\frac12-\frac{A+c_f/2}{2\sqrt{\Delta}}.
\end{aligned}
\end{equation}
A decrease in $c_\ell$ raises $\lambda_-$ and, while the mode still contracts, slows convergence. If $q_*>0$, an increase in $c_b$ or a decrease in $c_h$ lowers $\lambda_-$, so the mean-action channels speed convergence. An increase in $c_f$ slows convergence when $A+c_f/2<\sqrt{\Delta}$. Each statement uses the indicated sign conditions. For $c_f=c_b=0$, the opposite effects of state and action complementarity on the speed of convergence are the scalar results of Alvarez and Argente \cite{AlvarezArgente2026}.

For fixed $d_*>0$ and $Q>0$, the eigenvalues collide when
\begin{equation}
\label{eq:S-collision}
c_\ell^{\mathrm{coll}}=-1-\frac{(A+c_f/2)^2}{d_*Q}.
\end{equation}
At the collision, $\Delta=0$ and the two exponents meet at $c_f/2$; below it, the shifted system has purely imaginary eigenvalues, so the graph denominator oscillates as a function of the backward horizon and vanishes at a sequence of horizons. A global graph cannot extend through those zeros, although a specified boundary-value solution can still exist at other horizons, as Proposition~\ref{prop:S-transversality} states.

When $c_f>0$, the lower mode stops contracting before the collision. Its zero-growth threshold is
\begin{equation}
\label{eq:S-zero-growth}
c_\ell^{\mathrm{zero}}=-1-\frac{A(A+c_f)}{d_*Q},\qquad
c_\ell^{\mathrm{zero}}-c_\ell^{\mathrm{coll}}=\frac{c_f^2}{4d_*Q}>0,
\end{equation}
and between these thresholds both eigenvalues are real and positive, so the shifted matrix is still hyperbolic but the original aggregate flow has no contracting mode. When $c_f=0$, the zero-growth and collision thresholds coincide.

\section{The social planner}
\label{sec:S-planner}

A utilitarian planner chooses the population's actions and accounts for their effect on both means; the planner minimizes the population average of \eqref{eq:S-model}. We write
\[
x=\nu+z,\qquad \alpha=\mu+\eta,\qquad \E[z]=\E[\eta]=0.
\]
Then the centered and mean dynamics separate,
\begin{equation}
\label{eq:S-planner-dynamics}
dz=(Az+B\eta)dt+\sigma\,dW,\qquad
\dot\nu=a\nu+(B+c_b)\mu,
\end{equation}
and the cost separates because the cross terms have zero expectation,
\begin{equation}
\label{eq:S-social-cost}
\begin{aligned}
J_{\mathrm{pl}}=\frac12\bigg[&\E\int_0^T(Qz_t^2+R\eta_t^2)dt
 +G\E[z_T^2]\\
 &+\int_0^T\bigl(Q_{\mathrm{pl}}\nu_t^2+R_{\mathrm{pl}}\mu_t^2\bigr)dt
 +G_{\mathrm{pl}}\nu_T^2\bigg],
\end{aligned}
\end{equation}
where
\[
Q_{\mathrm{pl}}=Q(1+c_\ell)^2,\qquad
R_{\mathrm{pl}}=R(1+c_h)^2>0,\qquad
G_{\mathrm{pl}}=G(1+c_g)^2.
\]
The centered control is $\eta^*=-(B/R)P_tz$, which uses the same individual Riccati equation as the game, so the planner changes only the mean control.

Let $p^{\mathrm{pl}}$ denote the planner's costate for the mean. The mean problem is an ordinary linear-quadratic control problem, whose first-order conditions give
\begin{equation}
\label{eq:S-planner-system}
\begin{aligned}
\mu^{\mathrm{pl}}&=-\frac{B+c_b}{R_{\mathrm{pl}}}p^{\mathrm{pl}},\qquad
 d_{\mathrm{pl}}=\frac{(B+c_b)^2}{R_{\mathrm{pl}}},\\
\frac{d}{dt}\begin{bmatrix}p^{\mathrm{pl}}\\\nu\end{bmatrix}
 &=\begin{bmatrix}-a&-Q_{\mathrm{pl}}\\-d_{\mathrm{pl}}&a\end{bmatrix}
 \begin{bmatrix}p^{\mathrm{pl}}\\\nu\end{bmatrix},
\qquad p^{\mathrm{pl}}_T=G_{\mathrm{pl}}\nu_T.
\end{aligned}
\end{equation}
The planner's generator has zero trace, whereas the private aggregate generator has trace $c_f$; the difference comes from the planner's treatment of the mean-state drift, since its costate equation contains $-ap^{\mathrm{pl}}$ while the private equation contains $-Ap$. The planner also uses different state weights, action weights, and a different mean-control gain.

A factor-of-two rule would miss these changes. Even for the state target alone, the exact replacement is $c_\ell\mapsto2c_\ell+c_\ell^2$, because
\[
(1+c_\ell)^2=1+2c_\ell+c_\ell^2,
\]
and the analogous terminal replacement is $c_g\mapsto2c_g+c_g^2$. If $c_f=c_b=c_h=0$, these two substitutions reproduce the planner's mean system from the game's mean system; with drift or action interactions, \eqref{eq:S-planner-system} supplies the full comparison. The reduced pairing by itself gives no ranking of equilibrium and planner convergence rates.

Alvarez and Argente \cite{AlvarezArgente2026} state the correct rule in a parametrization with explicit aggregate-only terms. Their return contains $-\tfrac12X^T\Lambda_XX-\tfrac12\mA^T\Lambda_A\mA$, where $X$ and $\mA$ are the mean state and mean action, which does not affect an individual's choice, and with symmetric interaction matrices the planner's equations coincide with the equilibrium equations for the interaction matrices $2\Theta_X+\Lambda_X$ and $2\Theta_A+\Lambda_A$ (their Proposition~15). Our parametrization is the case
\[
\Theta_X=Qc_\ell,\qquad \Lambda_X=Qc_\ell^2,\qquad \Theta_A=Rc_h,\qquad \Lambda_A=Rc_h^2,
\]
since $Q+2\Theta_X+\Lambda_X=Q(1+c_\ell)^2=Q_{\mathrm{pl}}$ and $R+2\Theta_A+\Lambda_A=R(1+c_h)^2=R_{\mathrm{pl}}$, and the factor-of-two weights $Q(1+2c_\ell)$ and $R(1+2c_h)$ are what remains when the aggregate-only terms are dropped; the terminal weight follows the same rule with the aggregate-only weight $Gc_g^2$. Thus, aggregate-only terms that an agent ignores matter to the planner, as they do in a planner problem built from the second-order expansion of an underlying economy, and the drift spillovers $c_f$ and $c_b$, which lie outside their class and which the planner internalizes through $a$ and $B+c_b$, are the only further source of difference between \eqref{eq:S-planner-system} and the game. Ref.~\cite{AlvarezArgente2026} also notes that the planner's Riccati equation is symmetric even when the decentralized interactions are not reciprocal, because each interaction matrix enters the planner's conditions together with its transpose; in the present language, the planner's mean generator is Hamiltonian (conformally symplectic with rate $\rho$ under discounting) for every choice of interactions, whereas in more than one dimension the game's generator is conformally symplectic only under reciprocity, and then with rate $\rho+c_f$ (Sections~\ref{sec:S-discount} and~\ref{sec:md-si}).

The aggregate-only terms can also reverse the comparison between planner and equilibrium. Ref.~\cite{AlvarezArgente2026} does not compute the planner for its capital-accumulation example, but in the calibration of that example in ref.~\cite{QELQMFG} the planner's half-life of the capital stock is $4.8$ years against $5.0$ in equilibrium, whereas doubling the interactions and omitting the aggregate-only terms would give $6.25$.

\section{What individual and aggregate data reveal}
\label{sec:S-identification}

\subsection*{Individual adjustment and dispersion}
The individual response to a deviation from the mean is $-(B/R)P_t$, which does not depend on $c_f,c_b,c_\ell,c_h$, or $c_g$; the population interactions enter the mean path and the common part of each agent's action. Thus, a measured individual adjustment rate does not determine the aggregate adjustment rate.

For $e>0$, the larger stationary Riccati root is
\[
P_\infty=\frac{A+\sqrt{A^2+eQ}}{e},
\]
and if $G=P_\infty$, then $P_t=P_\infty$ on the entire finite horizon. The centered drift coefficient is $\gamma=A-eP_\infty=-\sqrt{A^2+eQ}$, and if $\gamma<0$ the stationary variance is $\sigma^2/(-2\gamma)$. For any initial variance $v_0$, the variance at time $t$ is
\begin{equation}
\label{eq:S-variance}
v(t)=e^{2\gamma t}v_0+\sigma^2\frac{e^{2\gamma t}-1}{2\gamma},
\end{equation}
where at $\gamma=0$ the last term is $\sigma^2t$. Gaussian initial data remain Gaussian, so the distribution at time $t$ has mean $\nu_t$ and variance $v(t)$.

Idiosyncratic noise changes the dispersion and the value level $r_t$, but it does not change $K$, the individual Riccati equation, or the aggregate graph. This conclusion uses the quadratic costs, the additive noise, and the interaction through the means; it is not a general claim about risk in mean field games.

\subsection*{Aggregate identification depends on the observations}
Assume $d_*\ne0$. Eliminating $p$ from \eqref{eq:S-aggregate} gives
\begin{equation}
\label{eq:S-aggregate-data}
\ddot\nu-c_f\dot\nu-\bigl[A(A+c_f)+d_*q_*\bigr]\nu=0,
\end{equation}
so a single stationary path $\nu_t=\nu_0e^{\lambda t}$ reveals the relation
\[
d_*q_*=(A+\lambda)(\lambda-a).
\]
For known $A$ and $c_f$, the observed exponent identifies this product, but it does not separate the state-cost coefficient $q_*$ from the action-related coefficient $d_*$; if $B+c_b\ne0$ and the drift coefficients are known, the mean action supplies the identity $\mu=(\dot\nu-a\nu)/(B+c_b)$ and gives no independent equation for that single path.

Finite-horizon data can reveal more. If $g_T\nu_T\ne0$ and the terminal weight is known, the boundary condition gives
\begin{equation}
\label{eq:S-terminal-identification}
d_*=\frac{a-\dot\nu_T/\nu_T}{g_T},
\end{equation}
and the full path can then identify $q_*$ through \eqref{eq:S-aggregate-data}, provided the required derivatives and the other coefficients are known. Identification therefore depends on the boundary data and the observations, and the stationary ambiguity is not an impossibility result for all data sets.

Alvarez and Argente \cite{AlvarezArgente2026} prove multidimensional versions in the discounted game with common jumps, which they relate to the missing-intercept problem. In the calibration of their capital-accumulation example in ref.~\cite{QELQMFG}, chosen so that a firm's deviation from the industry mean has a half-life of three years, the industry's capital stock has a half-life of five, a gap that demeaned data cannot reveal. Demeaned states and actions carry no information about $\Theta_X$ or $\Theta_A$, because their law of motion involves only the individual Riccati solution (their Proposition~17); when $\Theta_A$ and the individual primitives are known, an aggregate series identifies $\Theta_X$ constructively (Proposition~18); and further aggregate and individual series then identify $Q$, $A$, and, under a rank condition with $n=k$, $B$ (Propositions~19 and~20). The two interactions are not separately identified without a normalization or outside information, and our statement that a stationary exponent identifies only $d_*q_*$ is an instance of this, since only effective curvatures enter $K$.

The obstruction is a rescaling of the unobserved costate. For $c>0$, the map $(p,\nu)\mapsto(cp,\nu)$ multiplies the symplectic form by $c$ and conjugates the reduced generator with coefficients $(q_*,d_*)$ to the generator with coefficients $(cq_*,d_*/c)$; the diagonal entries, and with them the spectrum, are unchanged, the slope of the stationary graph is multiplied by $c$, and the mean path is the same. The mean action $\mu=-[B/(R(1+c_h))]\,p$ is also unchanged, because $d_*/c$ corresponds to the effective action weight $cR(1+c_h)$. In the vector game the map takes $(S,D,\Pi)$ to $(cS,D/c,c\Pi)$ and leaves $D\Pi$, and hence the mean flow on the graph, unchanged, which is the scaling that Alvarez and Argente use to show that the two interactions are not separately identified. With the individual primitives and $c_b$ fixed, the orbits of the rescaling in the plane of target coefficients are the rays from $(c_\ell,c_h)=(-1,-1)$, or from $(\Theta_X,\Theta_A)=(-Q,-\Gamma)$ in their notation, which ref.~\cite{QELQMFG} draws as half-life contours, along which every stationary aggregate statistic is constant; the product $d_*q_*$ is the invariant of the rescaling, and normalizing the action interaction fixes $c$.

\subsection*{Common noise belongs to a different existence argument}
The published model includes a common Brownian motion and nonlinear couplings $f,b,l,h,g$ \cite{LiMouWuZhou2023}, and its means are conditional expectations given the common noise. Under that paper's assumptions, namely bounded coupling functions, invertibility of the mean-action relation, nondegenerate common noise, and additional smoothness, one obtains a global classical master-equation solution without a monotonicity condition. Our nonzero affine coupling functions are unbounded, and we set the common-noise coefficient to zero, so we establish finite-horizon solvability through Proposition~\ref{prop:S-transversality} rather than by appeal to that theorem.

With common noise, the conditional population law is random, and its equation includes stochastic transport as well as a diffusion term, so one cannot obtain it by adding a variance to the deterministic population equation. In the nonlinear decoupling-field equation, common noise contributes a second derivative with respect to the mean, and that derivative vanishes on an affine field; thus a common-noise coefficient does not remove a pole of the affine graph equation merely by increasing diffusion. The bounded nonlinear theory and the affine calculation describe different regimes.

One additive case has an explicit solution. In ref.~\cite{AlvarezArgente2026}, a common shock $\Upsilon\,dJ_t$ with $J=N^+-N^-$ and independent Poisson counters of intensity $\kappa/2$ shifts every agent's state by $\pm\Upsilon$. The recursive value function is quadratic in the individual state $x$ and the aggregate state $X$, and the jump term is a second difference of a quadratic and is therefore constant in $(x,X)$. It enters only the constant coefficient, so the equations for the quadratic and cross coefficients do not involve the jump intensity, and the aggregate Riccati equation is that of the game without common noise (their Proposition~16), and the aggregate mean follows $dX=M_{\rm cl}X\,dt+\Upsilon\,dJ$ with the same closed-loop mean matrix $M_{\rm cl}$ as without jumps. This is aggregate-level certainty equivalence, consistent with the remark that a common-noise coefficient does not move the pole of the affine graph equation.

\section{Numerical method and reproducibility}
\label{sec:S-numerics}

\subsection*{A step that preserves the aggregate pairing}
Let $h>0$ and $M=K-\tfrac12c_fI_2$. For an invertible $I_2-\tfrac h2M$, define
\begin{equation}
\label{eq:S-step}
C_h=\left(I_2-\frac h2M\right)^{-1}
     \left(I_2+\frac h2M\right),\qquad
\Psi_h=e^{c_fh/2}C_h.
\end{equation}
The map $C_h$ applies the implicit midpoint rule to the Hamiltonian part, and the scalar exponential integrates the area growth exactly; since the two parts commute, $\Psi_h=e^{hK}+O(h^3)$.

\begin{proposition}[Discrete pairing]
\label{prop:S-discrete-pairing}
The step \eqref{eq:S-step} satisfies
\begin{equation}
\label{eq:S-discrete-conformal}
\Psi_h^T\J\Psi_h=e^{c_fh}\J,
\qquad \det\Psi_h=e^{c_fh}.
\end{equation}
Thus, the step preserves $e^{-c_ft_n}\omega_n$ at the nodes $t_n=nh$, up to floating-point error.
\end{proposition}

\begin{proof}
This is the standard fact that the Cayley transform of a Hamiltonian matrix is symplectic. The identity $M^T\J+\J M=0$ implies
\[
\left(I_2+\frac h2M\right)^T\J\left(I_2+\frac h2M\right)
 =\left(I_2-\frac h2M\right)^T\J\left(I_2-\frac h2M\right),
\]
and since the two factors are polynomials in $M$ and commute, their inverses give $C_h^T\J C_h=\J$. Furthermore, $\det C_h=1$, since $\tr M=0$ makes $\det(I_2+hM/2)=\det(I_2-hM/2)$. Multiplication by $e^{c_fh/2}$ gives both claims.
\end{proof}

The boundary-value computation transports the terminal vector backward,
\begin{equation}
\label{eq:S-discrete-bvp}
w_n=\Psi_h^{-(N_h-n)}\begin{bmatrix}g_T\\1\end{bmatrix},\qquad
Y_n=\frac{\nu_0}{(w_0)_2}w_n,\qquad N_hh=T,
\end{equation}
which enforces the initial mean and the terminal slope. On a fixed horizon, the global error is $O(h^2)$ when the continuous denominator $w_2(0)$ is nonzero, but the bound can become large near a zero of that denominator; exact preservation of the pairing does not remove this conditioning problem.

The eigenvalues of $M$ are $\pm\sqrt{\Delta}$, so the numerical multipliers are
\begin{equation}
\label{eq:S-multipliers}
\varrho_\pm=e^{c_fh/2}
 \frac{1\pm h\sqrt{\Delta}/2}{1\mp h\sqrt{\Delta}/2},\qquad
\varrho_+\varrho_-=e^{c_fh}.
\end{equation}
For real $\sqrt\Delta$, taking $h\sqrt\Delta<2$ keeps both denominators away from the midpoint pole, and for $\Delta<0$ the two multipliers have modulus $e^{c_fh/2}$. The method therefore retains the spectral pairing on both sides of the collision.

\begin{figure}[!t]
\centering
\includegraphics[width=.86\linewidth]{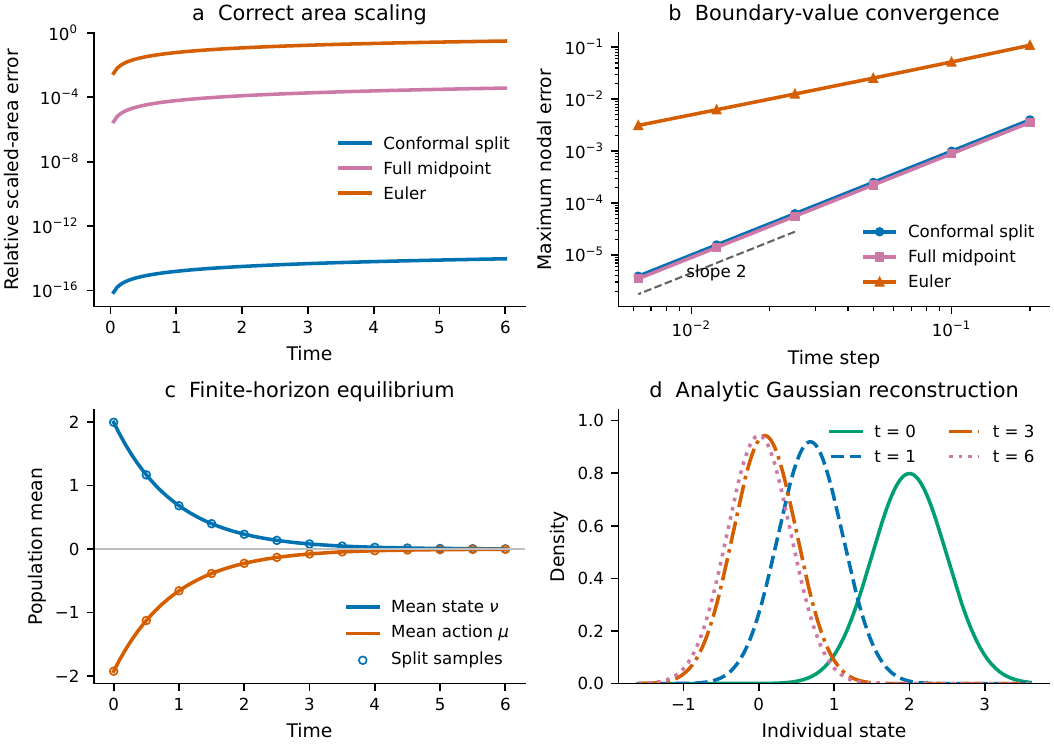}
\caption{The scalar game with the parameters of \eqref{eq:S-numerical-data}; the aggregate spectrum is $\{-1.07281,1.15281\}$, centered at $c_f/2=0.04$. \textbf{(a)} Relative error in the scaled area factor, accumulated from one-step determinants with $h=0.05$; this check avoids an ill-conditioned propagated basis. \textbf{(b)} Maximum error over the full boundary-value path: the conformal split and implicit midpoint applied directly to $K$ converge at order two, while Euler converges at order one. \textbf{(c)} Exact mean state and mean action (lines), with samples from the conformal split (circles). \textbf{(d)} Analytic Gaussian densities reconstructed at four times.}
\label{fig:S-numerics}
\end{figure}

\begin{figure}[!t]
\centering
\includegraphics[width=\textwidth]{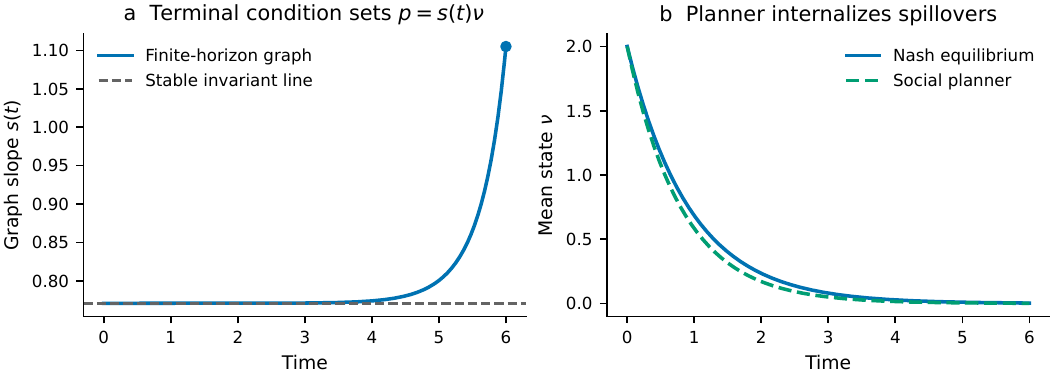}
\caption{\textbf{(a)} The finite-horizon graph slope $s(t)$ reaches the required terminal value $g_T=G$, while the stable invariant slope is approximately $0.770961$; the two slopes are close early in this example, but only the time-dependent graph meets the terminal condition. \textbf{(b)} The mean state under Nash equilibrium and under the utilitarian planner, with the same initial law and primitive coefficients; the planner uses the mean system \eqref{eq:S-planner-system}. All curves use the matrix-exponential solution, with the data in \eqref{eq:S-numerical-data}.}
\label{fig:S-graphs}
\end{figure}

\subsection*{Parameters and checks}
The companion script \path{lq_mfg_v9.py} generates Figures~\ref{fig:S-numerics} and~\ref{fig:S-graphs} and records its checks in \path{results_lq_v9.json}. The script uses
\begin{equation}
\label{eq:S-numerical-data}
\begin{gathered}
A=0.10,\quad B=Q=R=1,\quad
c_f=0.08,\quad c_b=0.30,\quad c_\ell=-0.25,\quad c_h=-0.20,\\
\sigma=0.60,\quad G=P_\infty,\quad c_g=0,\quad
T=6,\quad \nu_0=2,\quad v_0=0.25,
\end{gathered}
\end{equation}
which give $d_*=1.625$, $q_*=0.75$, $P_\infty\simeq1.104988$, and
\[
\lambda_-\simeq-1.072812,\qquad
\lambda_+\simeq1.152812.
\]
The collision and zero-growth thresholds are approximately $-1.012062$ and $-1.011077$, respectively. The example satisfies Corollary~\ref{cor:S-positive}, so its graph is finite throughout the horizon.

The code compares \eqref{eq:S-discrete-bvp} with the matrix-exponential solution \eqref{eq:S-bvp}, reporting the maximum Euclidean error over all time nodes and the change in that error as the step is halved, and it also measures the one-step pairing defect and accumulates the rescaled area factors. The area calculation uses products of one-step determinants, which avoids taking the determinant of a propagated basis whose two columns can become nearly parallel.

For $h=0.05$, the one-step pairing defect is $2.22\times10^{-16}$ and the final relative error in the rescaled area is $9.37\times10^{-15}$. Applying midpoint directly to $K$ gives a rescaled-area error of $3.72\times10^{-4}$, and forward Euler gives $0.310$. Both midpoint methods have second-order solution accuracy, and the split step also preserves the exact conformal factor, as Proposition~\ref{prop:S-discrete-pairing} predicts. Table~\ref{tab:S-convergence} reports the convergence of the split method.

\begin{table}[ht]
\centering
\caption{Convergence of the split method. The error is the maximum of $\|Y_n-Y(t_n)\|_2$ over the nodes; halving the step reduces this error by approximately four.}
\label{tab:S-convergence}
\begin{tabular}{rr}
\toprule
Step $h$ & Maximum nodal error\\
\midrule
$0.05000$ & $2.48653\times10^{-4}$\\
$0.02500$ & $6.21574\times10^{-5}$\\
$0.01250$ & $1.55386\times10^{-5}$\\
$0.00625$ & $3.88465\times10^{-6}$\\
\bottomrule
\end{tabular}
\end{table}

The density panels use the analytic Gaussian law with mean \eqref{eq:S-bvp} and variance \eqref{eq:S-variance}; they illustrate the population distribution but do not test a spatial discretization of the coupled value and population equations, and the demonstrated preservation result concerns the reduced aggregate method \eqref{eq:S-step}.

Figure~\ref{fig:S-graphs} separates the finite-horizon graph from the stable invariant line and compares the mean paths of the game and the planner. For these parameters, numerical quadrature of \eqref{eq:S-social-cost} gives total expected costs of $2.409874$ for the Nash equilibrium and $2.400932$ for the planner, and both totals include the same centered-state contribution, $1.331510$, so the planner reduces the mean-related contribution by choosing a different mean action.

\section{Discounted extension and admissibility}
\label{sec:S-discount}

The source model and the numerical illustration have no discount. For comparison with discounted economic models, we weight each future cost by $e^{-\rho(\tau-t)}$, with $\rho\geq0$, in the value at time $t$. The current-value Riccati equation becomes $\dot P=(\rho-2A)P+eP^2-Q$, and the aggregate equations become
\begin{equation}
\label{eq:S-discounted}
\dot Y=K_\rho Y,\qquad
K_\rho=\begin{bmatrix}\rho-A&-q_*\\-d_*&a\end{bmatrix},\qquad
K_\rho^T\J+\J K_\rho=(\rho+c_f)\J,
\end{equation}
so the spectral center is $(\rho+c_f)/2$ and the conserved rescaled pairing is $e^{-(\rho+c_f)t}\omega$; thus discount and mean-state drift contribute additively to the aggregate area-growth rate. The graph criterion and the numerical construction apply with $K_\rho$ and its trace in place of $K$ and $c_f$. The finite-horizon results carry over with $K_\rho$, a discounted affine case that the published common-noise theorem of Li, Mou, Wu, and Zhou does not treat, and Section~\ref{sec:S-infinite} adds the infinite-horizon count for $c_f\ne0$. For $c_f=c_b=0$ and an infinite horizon, the discounted game is a scalar special case of the game studied by Alvarez and Argente \cite{AlvarezArgente2026}, and Section~\ref{sec:md-si} gives the dictionary.

\subsection*{Thresholds and admissibility}
The eigenvalues of $K_\rho$ are $\lambda_\pm=\tfrac12(\rho+c_f)\pm\sqrt{\Delta_\rho}$, where
\begin{equation}
\label{eq:S-discount-delta}
\Delta_\rho=\Bigl(A+\frac{c_f-\rho}{2}\Bigr)^2+d_*q_*.
\end{equation}
For $d_*Q>0$, the collision ($\Delta_\rho=0$) and zero-growth ($\det K_\rho=0$, so that $\lambda_-=0$ when $\rho+c_f>0$) thresholds in the state target are
\begin{equation}
\label{eq:S-discount-thresholds}
c_\ell^{\mathrm{coll}}=-1-\frac{\bigl(A+\tfrac12(c_f-\rho)\bigr)^2}{d_*Q},\qquad
c_\ell^{\mathrm{zero}}=-1+\frac{(\rho-A)(A+c_f)}{d_*Q},
\end{equation}
and $c_\ell^{\mathrm{zero}}-c_\ell^{\mathrm{coll}}=(\rho+c_f)^2/(4d_*Q)>0$ when $\rho+c_f\ne0$. At $\rho=0$ these reduce to \eqref{eq:S-collision} and \eqref{eq:S-zero-growth}, and for $c_f=0$ the gap is $(\rho/2)^2/(d_*Q)$, which is the relation between the thresholds $\theta^*$ and $\theta^{**}$ in Alvarez and Argente's scalar analysis, with $\theta_X=Qc_\ell$ and, in their scalar notation, $d_*=b^2/(\gamma+\theta_A)$.

For $c_f=0$, a decrease in $c_\ell$ therefore moves the scalar game through four regimes: decay of the mean; a zero eigenvalue and a permanent mean; an equilibrium whose mean grows at a rate below $\rho/2$, which the discounted problem admits; and no equilibrium for a nonzero initial mean. An infinite-horizon equilibrium must have a mean path that is square-integrable under the discount, $\int_0^\infty e^{-\rho t}\nu_t^2\,dt<\infty$ (Section~\ref{sec:S-infinite} gives the precise definition); this concerns the growth of the mean against the discount and does not involve $c_f$. For $c_f\ne0$ the threshold $\rho/2$ therefore differs from the center $(\rho+c_f)/2$ of the spectrum of $K_\rho$, and Section~\ref{sec:S-infinite} shows what the separation does. The finite-horizon game has no analogue of the fourth regime, since beyond the collision a boundary-value solution exists except at horizons where $w_2(0)=0$ (Proposition~\ref{prop:S-transversality}); the terminal condition replaces admissibility as the selection principle.

\section{A vector LQ game and its symplectic spectral geometry}
\label{sec:md-si}
The scalar application admits a vector extension with reciprocal aggregate effects, and this section derives that extension and proves the stabilizing-graph proposition of the main text. The model follows the state and control target formulation of Li, Mou, Wu, and Zhou~\cite{LiMouWuZhou2023}, whose paper treats a scalar common-noise problem under different assumptions; the vector results below follow from the calculations here, with no common noise, and the scalar mean-state drift coefficient is $c_f$, as in the scalar model.

\subsection*{The mean equations close exactly}
Let $x\in\mathbb R^n$ and $\alpha\in\mathbb R^k$ denote an agent's state and control, and write $\nu=\mathbb E[x]$ and $\mu=\mathbb E[\alpha]$. The dynamics are
\begin{equation}
\label{eq:md-state}
dx=(Ax+B\alpha+F\nu+C\mu)\,dt+\Sigma\,dW,
\end{equation}
and an agent takes the mean paths as given and minimizes
\begin{equation}
\label{eq:md-cost}
\frac12\mathbb E\left[
\int_0^T\!\left\{(x+L\nu)^TQ(x+L\nu)
 +(\alpha+H\mu)^TR(\alpha+H\mu)\right\}dt
 +(x_T+L_T\nu_T)^TG(x_T+L_T\nu_T)\right],
\end{equation}
where all coefficient matrices are constant and $L_T$ denotes the terminal target matrix. We assume $Q,G\succeq0$, $R\succ0$, and $I_k+H$ invertible; the initial state has a finite second moment, the controls are square-integrable adapted processes, and the finite-horizon problem has no discount.

Let $y$ be the individual costate and let $p=\mathbb E[y]$. Individual optimality and the costate equation give
\begin{equation}
\label{eq:md-individual}
\alpha=-R^{-1}B^Ty-H\mu,
\qquad dy=(-A^Ty-Qx-QL\nu)\,dt+Z\,dW,
\end{equation}
and taking expectations solves the mean-action fixed point,
\begin{equation}
\label{eq:md-closure-coefficients}
\begin{aligned}
\mu&=-(I_k+H)^{-1}R^{-1}B^Tp,\\
S&=Q(I_n+L),\qquad
D=(B+C)(I_k+H)^{-1}R^{-1}B^T,\qquad
T_*=G(I_n+L_T),
\end{aligned}
\end{equation}
where the order of the matrix factors matters. The mean equations are therefore
\begin{equation}
\label{eq:md-general-generator}
\frac{d}{dt}\binom p\nu=K\binom p\nu,
\qquad K=\begin{pmatrix}-A^T&-S\\-D&A+F\end{pmatrix},
\qquad \nu(0)=\nu_0,\quad p(T)=T_*\nu(T).
\end{equation}
This reduction requires neither a Gaussian assumption nor a stationary individual Riccati solution. Given an aggregate solution, the individual feedback follows from $y=P_t(x-\nu)+p$, where $P_t$ solves the Riccati equation of the standard finite-horizon LQ problem,
\begin{equation}
\label{eq:md-individual-riccati}
\dot P=-A^TP-PA+PBR^{-1}B^TP-Q,\qquad P_T=G,
\end{equation}
which contains no population couplings. Convexity of the individual problem makes the optimality conditions sufficient, so each solution of the aggregate boundary problem produces a mean-field equilibrium, and uniqueness of that boundary problem gives uniqueness of the equilibrium feedback and induced law for a prescribed initial law.

\subsection*{Reciprocity gives a Hamiltonian matrix after a scalar shift}
In the canonical form with the order $(p,\nu)$,
\begin{equation}
\label{eq:md-canonical-test}
\J=\begin{pmatrix}0&-I_n\\I_n&0\end{pmatrix},
\qquad K^T\J+\J K=
\begin{pmatrix}D-D^T&-F\\F^T&S^T-S\end{pmatrix},
\end{equation}
so $K^T\J+\J K=c_f\J$ holds exactly when
\begin{equation}
\label{eq:md-reciprocity}
D=D^T,\qquad S=S^T,\qquad F=c_fI_n.
\end{equation}
These conditions are substantive in more than one dimension, and they concern this canonical pairing and a scalar conformal factor; a symmetric terminal matrix $T_*$ makes the terminal graph Lagrangian.

One useful family satisfies $C=\tilde c_bB$ for a scalar $\tilde c_b$, $QL=L^TQ$, and $RH=H^TR$. Then $S$ is symmetric, $D=(1+\tilde c_b)B[R(I_k+H)]^{-1}B^T$ is symmetric, and if $\tilde c_b>-1$ and $R(I_k+H)\succ0$, then $D\succeq0$, with $D\succ0$ when $B$ has full row rank; the terminal condition is reciprocal when $GL_T=L_T^TG$. No condition here requires $A$, $D$, and $S$ to commute, and these aggregate conditions alone do not assert that the full game has a potential.

Under~\eqref{eq:md-reciprocity}, set
\begin{equation}
\label{eq:md-shift}
A_*=A+\frac{c_f}{2}I_n,\qquad
M=K-\frac{c_f}{2}I_{2n}
 =\begin{pmatrix}-A_*^T&-S\\-D&A_*\end{pmatrix}.
\end{equation}
Direct multiplication gives $M^T\J+\J M=0$, so the shifted flow preserves the symplectic form, and the original flow satisfies
\begin{equation}
\label{eq:md-flow-pairing}
(e^{tK})^T\J e^{tK}=e^{c_ft}\J.
\end{equation}
The identity $M^T=-\J M\J^{-1}$ pairs the eigenvalues of $M$ under sign change, and real coefficients also pair them under complex conjugation, so the eigenvalues of $K$ have the symmetry stated in the main text, including algebraic multiplicities; in particular, the characteristic polynomial of $M$ is even.

\subsection*{The shifted stable subspace is a Lagrangian graph}
A matrix is \emph{hyperbolic} if it has no eigenvalue on the imaginary axis, and \emph{Hurwitz} if all its eigenvalues have negative real parts.

\begin{proposition}[The stabilizing graph]
\label{prop:md-graph}
Assume~\eqref{eq:md-reciprocity} and $D\succ0$. Then, the matrix $M$ is hyperbolic
if and only if there is a symmetric matrix $\Pi$ such that
\begin{equation}
\label{eq:md-algebraic-riccati}
A_*^T\Pi+\Pi A_*-\Pi D\Pi+S=0,
\qquad A_*-D\Pi\ \text{is Hurwitz}.
\end{equation}
This matrix is unique, and the stable subspace of $M$ is the Lagrangian graph $p=\Pi\nu$.
\end{proposition}

\begin{proof}
The only step that is not part of the standard invariant-subspace treatment of Riccati equations is the invertibility of the state projection, which follows, as in Alvarez and Argente's proof of their Proposition~8 \cite{AlvarezArgente2026}, from the Lagrangian pairing and $D\succ0$ alone, without a sign condition on $S$.

Suppose $M$ is hyperbolic. Spectral pairing gives an $n$-dimensional stable subspace $E^s$, and for $v,w\in E^s$, preservation of the symplectic form gives
\[
v^T\J w=(e^{tM}v)^T\J(e^{tM}w)\longrightarrow0,
\]
so $E^s$ is Lagrangian. If $(p,0)\in E^s$, invariance also places $(-A_*^Tp,-Dp)$ in $E^s$, and the pairing of these two vectors is $p^TDp=0$; since $D\succ0$, we have $p=0$, so the state projection is invertible. We write the subspace as $p=\Pi\nu$; the Lagrangian property gives $\Pi=\Pi^T$, invariance gives the Riccati equation in \eqref{eq:md-algebraic-riccati}, and the flow restricted to the graph is $\dot\nu=(A_*-D\Pi)\nu$, so this matrix is Hurwitz.

Conversely, suppose~\eqref{eq:md-algebraic-riccati} holds, and put $q=p-\Pi\nu$ and $A_c=A_*-D\Pi$. In the coordinates $(q,\nu)$, the shifted matrix becomes
\[
\begin{pmatrix}-A_c^T&0\\-D&A_c\end{pmatrix},
\]
which is hyperbolic with stable subspace $q=0$, and the uniqueness of this subspace gives the uniqueness of $\Pi$.
\end{proof}

This is an application of the Hamiltonian invariant-subspace approach to Riccati equations; see Megretski~\cite{Megretski2004}, Theorem~7.2, for the general graph criterion. As in Alvarez and Argente's argument, the projection condition needs only $D\succ0$, not $S\succeq0$.

The proposition also holds for $D\succeq0$ if $(A_*,D^{1/2})$ is stabilizable, i.e., if a control acting through $D^{1/2}$ can stabilize every nondecaying mode of $A_*$. To check the extension, let $\mathcal V=E^s\cap\{(p,0)\}$. The preceding pairing argument gives $Dp=0$ on $\mathcal V$, so $\mathcal V$ is invariant under $M$, and a nonzero $\mathcal V$ would contain a complex eigenvector with $-A_*^Tp=\lambda p$, $\operatorname{Re}\lambda<0$, and $D^{1/2}p=0$, i.e., an uncontrollable growing mode of $A_*$, contrary to stabilizability. Thus, the projection remains invertible. Stabilizability is also necessary, since a stabilizing $\Pi$ gives the stabilizing feedback $D^{1/2}\Pi$ through the input matrix $D^{1/2}$; for $D\succeq0$, therefore, a stabilizing graph exists if and only if $M$ is hyperbolic and $(A_*,D^{1/2})$ is stabilizable.

It should be noted that the proposition describes stability after the scalar shift. On this graph, the original mean flow has matrix $A+c_fI-D\Pi=A_*-D\Pi+c_fI/2$, and physical decay requires this matrix to be Hurwitz as well. The proposition alone is not an infinite-horizon equilibrium theorem; such a theorem must also specify admissibility and transversality conditions.

\subsection*{A determinant test detects only collisions at zero}
For $D\succ0$, define $N=S+A_*^TD^{-1}A_*$. A symmetric Riccati solution satisfies
\begin{equation}
\label{eq:md-N}
N=(A_*-D\Pi)^TD^{-1}(A_*-D\Pi),
\qquad \det M=(-1)^n\det D\det N,
\end{equation}
where the first identity follows by expanding the right-hand side and using \eqref{eq:md-algebraic-riccati}, and the second by a block determinant calculation. A stabilizing graph therefore requires $N\succ0$, and a singular $N$ detects a zero eigenvalue of $M$. However, $N\succ0$ does not imply hyperbolicity, since eigenvalues can also meet on the imaginary axis away from zero; the example below exhibits this second mechanism while $N$ remains positive definite.

\subsection*{A gradient drift can be sheared away}
The second mechanism requires a drift that is not a gradient. We call the mean drift a \emph{gradient drift} if $\Xi\equiv D^{-1}A_*$ is symmetric, so that $A_*\nu=D\,\nabla_\nu\bigl(\tfrac12\nu^T\Xi\nu\bigr)$ is a gradient in the metric defined by $D^{-1}$. Because the shifts that define $A_*$ are multiples of the identity, the condition is the same for $D^{-1}A$, with or without discounting.

\begin{proposition}[Gradient drift]
\label{prop:md-gradient}
Assume~\eqref{eq:md-reciprocity}, $D\succ0$, and that $\Xi=D^{-1}A_*$ is symmetric, and let $\varpi_1,\dots,\varpi_n$ be the eigenvalues of the symmetric matrix $D^{1/2}ND^{1/2}$, where $N=S+A_*^TD^{-1}A_*=S+\Xi D\Xi$. Then the shear $(p,\nu)\mapsto(p-\Xi\nu,\nu)$ is symplectic and conjugates $M$ to
\begin{equation}
\label{eq:md-gradient-shear}
\widetilde M=\begin{pmatrix}0&-N\\-D&0\end{pmatrix}.
\end{equation}
The eigenvalues of $M$ are $\pm\sqrt{\varpi_j}$, each real or purely imaginary, so $M$ has no complex quartet. The matrix $M$ is hyperbolic if and only if $N\succ0$, and then the graph of Proposition~\ref{prop:md-graph} and its closed loop are
\begin{equation}
\label{eq:md-gradient-graph}
\Pi=\Xi+D^{-1/2}\bigl(D^{1/2}ND^{1/2}\bigr)^{1/2}D^{-1/2},
\qquad
A_*-D\Pi=-D^{1/2}\bigl(D^{1/2}ND^{1/2}\bigr)^{1/2}D^{-1/2},
\end{equation}
so the modes on the graph are real, with rates $-\sqrt{\varpi_j}$.
\end{proposition}

\begin{proof}
The shear has matrix $\left(\begin{smallmatrix}I&-\Xi\\0&I\end{smallmatrix}\right)$, which preserves $\J$ because $\Xi$ is symmetric. With $q=p-\Xi\nu$ and $A_*^T=\Xi D$, the shifted equations give $\dot\nu=D\Xi\nu-D(q+\Xi\nu)=-Dq$ and $\dot q=-\Xi D(q+\Xi\nu)-S\nu+\Xi Dq=-N\nu$, which is~\eqref{eq:md-gradient-shear}. Since the diagonal blocks of $zI-\widetilde M$ commute with everything, $\det(zI-\widetilde M)=\det(z^2I-DN)$, and $DN$ is similar to $D^{1/2}ND^{1/2}$, which gives the spectrum, including multiplicities; it contains no eigenvalue on the imaginary axis exactly when every $\varpi_j>0$, that is, when $N\succ0$. Writing $W=D^{-1/2}(D^{1/2}ND^{1/2})^{1/2}D^{-1/2}$, we have $WDW=N$, and $\Pi=\Xi+W$ is symmetric; expanding with $A_*=D\Xi$ gives $A_*^T\Pi+\Pi A_*-\Pi D\Pi+S=\Xi D\Xi-WDW+S=0$, and $A_*-D\Pi=-DW$ is similar to $-(D^{1/2}ND^{1/2})^{1/2}$, which is Hurwitz, so uniqueness in Proposition~\ref{prop:md-graph} identifies $\Pi$.
\end{proof}

Four consequences connect this proposition to the economic analysis. First, the necessary condition $N\succ0$ of~\eqref{eq:md-N} is also sufficient for a gradient drift. With the discounted shift and $c_f=0$, $N$ is the matrix $E$ of Alvarez and Argente \cite{AlvarezArgente2026} (their equation~(18); their proof of Proposition~9 completes the same square), and their Proposition~9 assumes $D\succ0$, so a two-dimensional example of the kind they describe, in which $E$ is positive definite but no admissible invariant subspace exists, must have a drift that is not a gradient. Second, a Krein collision, in which imaginary pairs meet away from zero and leave the imaginary axis as a complex quartet, as in the example below, requires a drift that is not a gradient. Third, with $D$ fixed and $N\succ0$ at both parameter values, so that the graph exists, each $\varpi_j$ rises with $S$ in the Loewner order, by Weyl's monotonicity theorem, so a lower $\Theta_X$ in that order raises every eigenvalue on the graph; this extends their Proposition~12, which assumes $Q+\Theta_X\succ0$ and $\Gamma+\Theta_A\succ0$ (the standing assumptions of their Section~4.3) and whose hypothesis, symmetry of $[B(\Gamma+\Theta_A)^{-1}B^T]^{-1}A_{\mathrm{AA}}$, is our gradient condition. Fourth, if $A_*=a_*I$, then $D^{1/2}ND^{1/2}=D^{1/2}SD^{1/2}+a_*^2I$, so $\varpi_j=a_*^2+\lambda_j(D^{1/2}SD^{1/2})$, where $\lambda_j(\cdot)$ denotes the eigenvalues of a symmetric matrix, and the eigenvalues of $K$ are $c_f/2\pm\sqrt{\varpi_j}$, or $(\rho+c_f)/2\pm\sqrt{\varpi_j}$ with discounting; with $c_f=0$, $A_{\mathrm{AA}}=a_{\mathrm{AA}}I$, and $a_*=-(a_{\mathrm{AA}}+\rho/2)$ this extends their Proposition~13, which, like Proposition~12, assumes $Q+\Theta_X\succ0$ and $\Gamma+\Theta_A\succ0$, and for $n=1$ it is the scalar formula of the main text. When $S\succeq0$, the $\lambda_j(D^{1/2}SD^{1/2})$, which are also the eigenvalues of $S^{1/2}DS^{1/2}$, rise with $D$, so a lower $\Theta_A$ in the Loewner order, with $\Gamma+\Theta_A\succ0$ at both values and $B$ fixed, lowers every eigenvalue on the graph whenever the graph exists.

\subsection*{Terminal data determine the finite-horizon graph}
Assume~\eqref{eq:md-reciprocity} and $T_*=T_*^T$, and propagate the terminal graph backward,
\begin{equation}
\label{eq:md-terminal-projection}
\binom{U(t)}{V(t)}=e^{(t-T)K}\binom{T_*}{I_n}.
\end{equation}
A unique aggregate solution exists for every initial mean exactly when $V(0)$ is invertible, and a graph exists at every time exactly when $V(t)$ is invertible throughout $[0,T]$, in which case $\Pi(t)=U(t)V(t)^{-1}$ is symmetric and satisfies
\begin{equation}
\label{eq:md-finite-riccati}
\dot\Pi+A_*^T\Pi+\Pi A_*-\Pi D\Pi+S=0,
\qquad \Pi(T)=T_*.
\end{equation}
Indeed, every terminal point has the form $(T_*\eta,\eta)$, so its mean at time $t$ is $V(t)\eta$, which proves the projection criterion; the conformal identity~\eqref{eq:md-flow-pairing} preserves the Lagrangian property of the terminal graph, which gives the symmetry of $\Pi(t)$; and differentiating the graph gives~\eqref{eq:md-finite-riccati}.

If $S,D,T_*\succeq0$, the projection is invertible for every finite horizon and $\Pi(t)\succeq0$. To prove this, we remove the common growth by writing $(p,\nu)=e^{c_ft/2}(\widetilde p,\widetilde\nu)$, so that the shifted flow satisfies
\begin{equation}
\label{eq:md-energy}
\frac{d}{dt}(\widetilde p^T\widetilde\nu)
=-\widetilde\nu^TS\widetilde\nu-\widetilde p^TD\widetilde p.
\end{equation}
A vector in the kernel of $V(t_0)$ would give a path with $\widetilde\nu(t_0)=0$ and $\widetilde p(T)=T_*\widetilde\nu(T)$, and integrating \eqref{eq:md-energy} from $t_0$ to $T$ yields
\[
\widetilde\nu(T)^TT_*\widetilde\nu(T)
+\int_{t_0}^T(\widetilde\nu^TS\widetilde\nu+
\widetilde p^TD\widetilde p)\,dt=0.
\]
All terms are nonnegative, so $D\widetilde p=0$ and $\dot{\widetilde\nu}=A_*\widetilde\nu$; the initial condition then gives $\widetilde\nu=0$, and the terminal condition gives $\widetilde p=0$. Thus, the projection has zero kernel on each subinterval, and for an arbitrary initial mean the same energy identity gives $\widetilde\nu(t_0)^T\Pi(t_0)\widetilde\nu(t_0)\geq0$. Note that this finite-horizon argument requires no spectral gap.

\subsection*{A coupled two-state example separates the two tests}
Take $n=k=2$, $B=Q=R=G=I_2$, and $C=H=L_T=0$, and set
\begin{equation}
\label{eq:md-example}
\Omega=\begin{pmatrix}0&-2\\2&0\end{pmatrix},\qquad
A=\Omega-0.04I_2,\quad F=0.08I_2,\quad
L(\vartheta)=\operatorname{diag}(\vartheta-2,\vartheta+1),
\end{equation}
where the parameter $\vartheta$ shifts both state targets. Then $D=I_2$, $T_*=I_2$, and $S(\vartheta)=\operatorname{diag}(\vartheta-1,\vartheta+2)$. The individual costs remain convex for every $\vartheta$, although the effective mean weight $S(\vartheta)$ can be indefinite, and the rotation couples the two state components, whose target effects differ; the matrices $\Omega$ and $S(\vartheta)$ do not commute. Since $A_*=A+c_fI_2/2=\Omega$ and $D=I_2$, the drift is a pure rotation, hence not a gradient, which Proposition~\ref{prop:md-gradient} shows is necessary for the complex quartet below.

The shifted generator and its characteristic polynomial are
\begin{equation}
\label{eq:md-polynomial}
M_\vartheta=\begin{pmatrix}\Omega&-S(\vartheta)\\-I_2&\Omega\end{pmatrix},
\qquad
\det(zI_4-M_\vartheta)=z^4+(7-2\vartheta)z^2+(\vartheta+3)(\vartheta+6).
\end{equation}
One way to obtain the polynomial is to eliminate $p$, which gives $\ddot\nu=2\Omega\dot\nu+(4I_2+S)\nu$, whose characteristic determinant is $(z^2-\vartheta-3)(z^2-\vartheta-6)+16z^2$. The discriminant of the quadratic in $z^2$ is $-23-64\vartheta$, so two imaginary pairs meet at
\begin{equation}
\label{eq:md-collision}
\vartheta_*=-\frac{23}{64},\qquad z=\pm i\frac{\sqrt{247}}8,
\qquad \det M_{\vartheta_*}=\left(\frac{247}{64}\right)^2>0.
\end{equation}
For $-1/2\leq \vartheta<\vartheta_*$ the spectrum consists of two imaginary pairs, and for $\vartheta_*<\vartheta\leq1/2$ it forms a complex quartet with nonzero real parts, while $N=\operatorname{diag}(\vartheta+3,\vartheta+6)\succ0$ throughout this interval. Thus, the necessary determinant condition cannot distinguish these regimes.

At $\vartheta=0$, the shifted eigenvalues are approximately $\pm0.609361\pm1.967567i$, and the stable graph is
\[
\Pi\simeq\begin{pmatrix}0.504811&0.343146\\0.343146&0.713910\end{pmatrix}.
\]
The original flow adds $0.04$ to each eigenvalue, so mean deviations on this invariant graph oscillate while they decay, with real part approximately $-0.569361$. These stationary modes describe adjustment on the invariant graph, not the full finite-horizon path.

\paragraph{At $T=1$ the finite-horizon equilibrium survives the collision.}
Choose $T=1$, so that the terminal graph is $p(T)=\nu(T)$. We claim that it projects invertibly at every time for all $\vartheta\in[-1/2,1/2]$, and the claim follows from an energy bound rather than from a numerical grid. The point of the argument is that the rotation does not change the eigenvalues of $S(\vartheta)$, so the lower bound on the rotated weight below is uniform in time and in $\vartheta$, and it is this uniformity that lets a single horizon serve across the whole collision.

Consider any remaining horizon $0<\tau\leq1$ and suppose that its projection has a nonzero kernel. We remove the scalar growth and write $\widetilde\nu(t)=e^{\Omega t}w(t)$ on this interval, with its initial time reset to zero; the shifted state equation then gives $\widetilde p(t)=-e^{\Omega t}w'(t)$, and hence
\[
w''=S_{\rm rot}(t)w,\qquad w(0)=0,\qquad w'(\tau)=-w(\tau),
\quad S_{\rm rot}(t)=e^{-\Omega t}S(\vartheta)e^{\Omega t}.
\]
Since the rotation is orthogonal, $S_{\rm rot}(t)\succeq-\tfrac32 I_2$, and integration by parts gives
\[
0=\int_0^\tau |w'|^2\,dt+
  \int_0^\tau w^TS_{\rm rot}w\,dt+|w(\tau)|^2.
\]
Since $w(0)=0$, the Cauchy--Schwarz inequality gives $\int_0^\tau|w|^2dt\leq(\tau^2/2)\int_0^\tau|w'|^2dt$, so the right-hand side of the preceding identity is at least
\[
\left(1-\frac{3\tau^2}{4}\right)\int_0^\tau|w'|^2dt+|w(\tau)|^2,
\]
which is positive for a nonzero path when $\tau\leq1$. This contradiction proves invertibility at every intermediate time.

\paragraph{Long horizons.} The energy bound covers every horizon $\tau<2/\sqrt3$, and at longer horizons the two sides of the collision behave differently. For $\vartheta<\vartheta_*$ the spectrum of $M_\vartheta$ is elliptic, the propagated terminal graph rotates, and the projection $V$ becomes singular at isolated horizons, the conjugate points of the boundary problem: the first is approximately $6.73$ at $\vartheta=-1/2$, $8.79$ at $\vartheta=-0.45$, $13.80$ at $\vartheta=-0.4$, and $28.37$ at $\vartheta=-0.37$. It diverges as $\vartheta$ increases to $\vartheta_*$, roughly like $(\vartheta_*-\vartheta)^{-1/2}$: at these four values its product with $(\vartheta_*-\vartheta)^{1/2}$ lies between $2.5$ and $3$. For $\vartheta>\vartheta_*$ the quartet is hyperbolic and the stable graph exists. Backward propagation by $e^{-\tau M_\vartheta}$ amplifies the stable subspace $E^s$ of $M_\vartheta$ relative to the unstable subspace $E^u$, so a terminal plane that meets $E^u$ only at zero converges to $E^s$ as $\tau\to\infty$; since $E^s$ is the graph $p=\Pi\nu$, the projection is then invertible at all sufficiently long horizons, and failures can occur only at bounded horizons; here the plane $p=\nu$ meets $E^u$ only at zero, which we check numerically. We find no failure up to $T=200$: the computation normalizes the propagated basis at each step, detects a failure as a sign change of $\det V$ or a smallest singular value of the normalized mean block below $10^{-6}$, and that singular value stays above $0.58$ on a grid of $\vartheta$ values in $(\vartheta_*,1/2]$ (Figure~\ref{fig:md-collision}(c) of the main text). The collision therefore removes failures of the finite-horizon equilibrium rather than causing them.

\subsection*{Discounting and the planner}
These two extensions explain which parts of the geometry come from population effects. With discount rate $\rho\geq0$, we use current-value costates and weight the running costs by $e^{-\rho t}$ and the terminal cost by $e^{-\rho T}$. The individual Riccati equation gains $+\rho P$ on its right-hand side, the game's upper-left block becomes $\rho I-A^T$, its conformal factor is $\rho+c_f$, and $A_*$ becomes $A+(c_f-\rho)I/2$; the preceding arguments then apply with these replacements. A shift by $(\rho+c_f)/2$ does not by itself impose the integrability conditions of an infinite-horizon discounted problem.

For a utilitarian planner, the mean state and action weights are $S_{\rm pl}=(I+L)^TQ(I+L)$ and $R_{\rm pl}=(I+H)^TR(I+H)$, and the mean drift uses $A+F$ and $B+C$, so the planner's mean costate $p^{\mathrm{pl}}$ and mean state have generator
\begin{equation}
\label{eq:md-planner}
K_{\rm pl}=\begin{pmatrix}
\rho I-(A+F)^T&-S_{\rm pl}\\
-(B+C)R_{\rm pl}^{-1}(B+C)^T&A+F
\end{pmatrix},
\end{equation}
which satisfies $K_{\rm pl}^T\J+\J K_{\rm pl}=\rho \J$ for any $F$. The planner internalizes the mean-state drift effect; in the reciprocal game, that effect instead adds $c_f$ to the conformal rate. This extends the scalar comparison without asserting a universal factor between game and planner eigenvalues.

\subsection*{Mean-flow volume and the distance to the symmetry line}
Assume~\eqref{eq:md-reciprocity} and the hypotheses of Proposition~\ref{prop:md-graph}. On the graph $p=\Pi\nu$, the mean flow is $\dot\nu=A_\nu\nu$ with $A_\nu=(A_*-D\Pi)+\tfrac12c_fI_n$. Let $\zeta_1,\dots,\zeta_n$ be the eigenvalues of the Hurwitz matrix $A_*-D\Pi$, counted with multiplicity, and put $\delta_j=-\operatorname{Re}\zeta_j>0$; these are the eigenvalues of the stable half of $M$, and $\delta_j$ is the distance of the corresponding eigenvalue of $K$ from the line $\operatorname{Re}\lambda=c_f/2$. Since complex eigenvalues occur in conjugate pairs,
\begin{equation}
\label{eq:md-trace-gap}
\tr A_\nu=\frac n2c_f-\sum_{j=1}^n\delta_j.
\end{equation}
By Liouville's formula, the flow $\dot\nu=A_\nu\nu$ multiplies the volume of any set of initial means by $e^{t\,\tr A_\nu}$, and with discounting $c_f$ is replaced by $\rho+c_f$. Persistence, measured by volume contraction, is therefore ordered by the summed gap; in the scalar case the gap is $\sqrt{\Delta}$ and vanishes at the collision.

Alvarez and Argente \cite{AlvarezArgente2026} show that, for $c_f=0$ and under $Q+\Theta_X\succ0$ and $\Gamma+\Theta_A\succ0$, the trace of the closed-loop matrix rises when $\Theta_X$ falls (more state complementarity) and falls when $\Theta_A$ falls (more action complementarity), their Lemma~2, with the volume version in their Proposition~11. By \eqref{eq:md-trace-gap} with $\rho$ in place of $c_f$, the first statement says that state complementarity shrinks the summed gap. The trace does not order individual eigenvalues, however: in their two-dimensional example ($\rho=0$, drift matrix and two effective state curvatures as in their Section~4.3) the stabilizing Riccati solutions are ordered, yet the closed-loop spectra are approximately $\{-3.02,-6.55\}$ and $\{-1.56,-22.68\}$, so one eigenvalue rises and the other falls. In that example $D^{-1}A_{\mathrm{AA}}=\left(\begin{smallmatrix}16&35\\5&11\end{smallmatrix}\right)$ is not symmetric, so the drift is not a gradient, and the third consequence of Proposition~\ref{prop:md-gradient}, with $D$ fixed, gives the eigenvalue-wise ordering whenever it is. The script \path{alvarez_argente_checks_v18.py} reproduces these values from their matrices.

\subsection*{Relation to the game of Alvarez and Argente}
Alvarez and Argente \cite{AlvarezArgente2026} maximize a discounted infinite-horizon return whose benchmark part is $-\tfrac12x^TQx-X^T\Theta_Xx-\tfrac12\alpha^T\Gamma\alpha-\mathsf{A}^T\Theta_A\alpha$, where $X$ and $\mathsf A$ are the mean state and mean action, with drift $B\alpha-A_{\mathrm{AA}}x$. With our drift spillovers $F$ and $C$ set to zero (our $C$ is not their state--action cross term), their game is ours with
\[
\Gamma=R,\qquad \Theta_X=L^TQ,\qquad \Theta_A=H^TR,\qquad A_{\mathrm{AA}}=-A,
\]
together with the aggregate-only weights $\Lambda_X=L^TQL$ and $\Lambda_A=H^TRH$ of their general return, which enter only the planner's problem (Section~\ref{sec:S-planner}), and their value function is the negative of our cost-to-go. Then $S=Q(I+L)=Q+\Theta_X^T$ and $D=B(\Gamma+\Theta_A^T)^{-1}B^T$, and the conditions $QL=L^TQ$ and $RH=H^TR$ of the family above say that $\Theta_X$ and $\Theta_A$ are symmetric, which is their Assumption~AM.4; then $\Theta_X=QL$, $\Theta_A=RH$, $S=Q+\Theta_X$, and $D=B(\Gamma+\Theta_A)^{-1}B^T$. Their general return also contains an own state--action cross term and the mixed interactions $\Theta_{X\alpha}$ and $\Theta_{xA}$, which our model sets to zero, and Section~\ref{sec:S-infinite} shows that their restriction $\Theta_{X\alpha}=\Theta_{xA}$ is the remaining part of reciprocity.

\emph{Shear.} Their Hamiltonian matrix $\mathcal H$ (their equation~(14)) acts on $(\beta_1,X)$, where $\beta_1$ is the coefficient of the linear term in the value function, and is built from the stationary individual solution $\bar\beta_2$. The change of variables $(\beta_1,X)\mapsto(\beta_1+\bar\beta_2X,X)$ is symplectic because $\bar\beta_2$ is symmetric, and using their individual Riccati equation, it takes $\mathcal H$ to
\[
\begin{pmatrix}\rho I_n+A_{\mathrm{AA}}^T&S\\ D&-A_{\mathrm{AA}}\end{pmatrix},
\]
which, after $p\mapsto-p$ and $A_{\mathrm{AA}}=-A$, is $K_\rho$ of \eqref{eq:S-discounted} with $c_f=0$. The new coordinate $\beta_1+\bar\beta_2X$ is the mean marginal value, $-p$, and $\beta_1$ is $-\varphi_t$ of \eqref{eq:S-reconstruction} when $P_t=P_\infty$. Their equilibrium matrix $P_{\mathrm{AA}}$ solves $P_{\mathrm{AA}}DP_{\mathrm{AA}}=S+\rho P_{\mathrm{AA}}+P_{\mathrm{AA}}A_{\mathrm{AA}}+A_{\mathrm{AA}}^TP_{\mathrm{AA}}$ and equals $-\Pi$, the graph slope of Proposition~\ref{prop:md-graph} with the discounted shift; the shear explains why $P_{\mathrm{AA}}$ solves a simpler Riccati equation than the matrix that multiplies $X$ in $\beta_1$.

\emph{Spectrum, uniqueness, existence.} Our pairing about $(\rho+c_f)/2$ extends their Proposition~5 to $c_f\neq0$, and their uniqueness result (Proposition~8) corresponds, under hyperbolicity, to the uniqueness of the stable subspace in Proposition~\ref{prop:md-graph} and to the case $c_f=0$ of Proposition~\ref{prop:S-admissible}; without hyperbolicity it follows from their isotropy argument, which Section~\ref{sec:S-infinite} extends to $c_f\geq0$. Their sufficient condition for existence, $Q+\Theta_X\succ0$ and $\Gamma+\Theta_A\succ0$, is the infinite-horizon counterpart of the finite-horizon result for $S,D,T_*\succeq0$ above, with stabilizability when $D$ is singular. They also give a necessary matrix condition and note that one can construct a two-dimensional example in which $E$ is positive definite although no admissible invariant subspace exists (Proposition~9 and the discussion after it); Proposition~\ref{prop:md-gradient} shows that the strict condition is sufficient for a gradient drift, so such an example must have a drift that is not a gradient, whereas our two-state example shows the opposite dissociation, namely a nonzero-frequency collision with a unique finite-horizon equilibrium. Their uncontrolled forcing states (their Appendix~G) make $D$ singular, and, for $c_f=0$ and a stabilizable controlled block, their requirement that the eigenvalues of $-A_{22}$ have real parts below $\rho/2$ is the stabilizability condition under which Proposition~\ref{prop:md-graph} extends to $D\succeq0$. The drift spillovers $F$ and $C$ lie outside their class.

\emph{Higher moments.} In their Section~8, a one-dimensional state is coupled through its first $\bar r$ moments, with $\bar r$ even, and the linearization around the zero-mean invariant distribution (their equation~(40)) is a system for one costate deviation $\hat\beta_1$ and $\bar r$ moment deviations. Their Proposition~23 shows that the coupling coefficients enter the eigenvalues only through a combination $\bar\theta$ weighted by invariant even moments, and only through one pair symmetric about $\rho/2$, which is their scalar pair with $\bar\theta$ in place of the scalar state interaction; the remaining $\bar r-1$ eigenvalues, $r$ times the individual closed-loop rate for $r=2,\dots,\bar r$, do not involve the couplings and generically have no partners about $\rho/2$. The couplings on even moments still affect the equilibrium path (their comment~8). One costate thus faces several forward moments, and the system, of odd dimension $\bar r+1$, cannot be Hamiltonian, so reciprocity holds only for the pair that involves the costate. Because the weights in $\bar\theta$ are invariant moments that depend on the idiosyncratic variance, idiosyncratic risk can affect persistence, and certainty equivalence can fail.

\subsection*{Reproducibility}
Running \path{multidimensional_lq_v18.py} reproduces Figure~\ref{fig:md-collision} of the main text, including the failure horizons of its panel~(c), the check to $T=200$, and the numerical checks in \path{multidimensional_lq_results_v18.json}, and running \path{exact_checks_v9.py} verifies the polynomial and collision identities with exact arithmetic, with results in \path{exact_check_results_v9.json}; the finite-horizon conclusion itself follows from the energy proof. Running \path{alvarez_argente_checks_v18.py}, which needs only NumPy, verifies the shear identity, the trace identity \eqref{eq:md-trace-gap}, the discounted threshold gap \eqref{eq:S-discount-thresholds}, and the two-dimensional example of Alvarez and Argente \cite{AlvarezArgente2026}; it also verifies Proposition~\ref{prop:md-gradient} and their Proposition~13 on random gradient drifts, the counts of Proposition~\ref{prop:S-admissible}, the scalar test \eqref{eq:S-determinacy} and its boundary case, the trace of the mixed-interaction system, the costate rescaling of Section~\ref{sec:S-identification}, and the planner weights of Section~\ref{sec:S-planner}.

\section{Infinite-horizon equilibria when the center moves}
\label{sec:S-infinite}

This section uses the vector model and Proposition~\ref{prop:md-graph} of Section~\ref{sec:md-si}, with the discounted replacements listed there.

\subsection*{Equilibria and admissible solutions}
We treat the infinite-horizon game with $c_f\ne0$, in the vector form of Section~\ref{sec:md-si} with the discounted replacements listed there, so that $K_\rho$ has upper-left block $\rho I-A^T$ and lower-right block $A+c_fI$, the shifted drift is $A_*=A+\tfrac12(c_f-\rho)I$, and $M_\rho=K_\rho-\tfrac12(\rho+c_f)I_{2n}$ is Hamiltonian under~\eqref{eq:md-reciprocity}. For $\rho>0$, an \emph{infinite-horizon equilibrium} is a pair of deterministic paths $(\nu,\mu)$ with $\int_0^\infty e^{-\rho t}(|\nu_t|^2+|\mu_t|^2)\,dt<\infty$ such that, when each agent minimizes over controls with $\E\int_0^\infty e^{-\rho t}(|x_t|^2+|\alpha_t|^2)\,dt<\infty$, the optimal state and action have means $\nu$ and $\mu$; with $\rho=0$ and nonzero noise no control satisfies this integrability condition, so we take $\rho>0$. We call a solution of $\dot Y=K_\rho Y$ \emph{admissible} if $\int_0^\infty e^{-\rho t}(|p_t|^2+|\nu_t|^2)\,dt<\infty$, and we write $E^{\rm adm}$ for the invariant subspace of $K_\rho$ for the eigenvalues with real parts below $\rho/2$; the proof below shows that the admissible solutions are those that start in $E^{\rm adm}$. When $D\succ0$, a component of a solution along the eigenvalues with real parts at or above $\rho/2$ always appears in the mean path: the initial vectors in the invariant subspace for these eigenvalues whose mean path vanishes form a $K_\rho$-invariant subspace, which, if nonzero, would contain an eigenvector $(p,0)$, and such an eigenvector requires $Dp=0$, hence $p=0$. The condition on $\nu$ alone used above is then equivalent.

\begin{proposition}[Counting infinite-horizon equilibria]
\label{prop:S-admissible}
Assume $\rho>0$, \eqref{eq:md-reciprocity}, $D\succ0$, and that the individual discounted problem has a stabilizing Riccati solution $P_\infty$, so that $A_{\rm cl}=A-BR^{-1}B^TP_\infty$ has eigenvalues with real parts below $\rho/2$; this holds when $Q\succ0$, since $D\succ0$ forces $B$ to have full row rank. Suppose that $M_\rho$ is hyperbolic and that $K_\rho$ has no eigenvalue on the line $\operatorname{Re}\lambda=\rho/2$, and let $m_b$ be the number of eigenvalues of $K_\rho$, counted with algebraic multiplicity, whose real parts lie strictly between $\rho/2$ and $(\rho+c_f)/2$.
\begin{enumerate}
\item If $m_b=0$, then for every initial mean there is exactly one infinite-horizon equilibrium, and on it $p=\Pi\nu$, where $\Pi$ is the stabilizing graph of Proposition~\ref{prop:md-graph} for $M_\rho$.
\item If $m_b>0$ and $c_f<0$, then for every initial mean the equilibria form an affine family of dimension $m_b$.
\item If $m_b>0$ and $c_f>0$, then equilibria exist only for initial means in a subspace of dimension $n-m_b$, and they are unique there.
\end{enumerate}
\end{proposition}

For $c_f=0$ the two lines coincide and $m_b=0$; under hyperbolicity this recovers the uniqueness result of Alvarez and Argente \cite{AlvarezArgente2026} (their Proposition~8, which does not need hyperbolicity), and it also gives existence, which their Proposition~9 gives under $Q+\Theta_X\succ0$ and $\Gamma+\Theta_A\succ0$. For $c_f\ge0$ uniqueness needs no hyperbolicity: for $v,w\in E^{\rm adm}$, $e^{(\rho+c_f)t}\,v^T\J w=(e^{tK_\rho}v)^T\J(e^{tK_\rho}w)$ grows more slowly than $e^{\rho t}$, so $v^T\J w=0$, $E^{\rm adm}$ is isotropic, and the pairing argument in the proof of Proposition~\ref{prop:md-graph} makes the projection onto the means injective on it; this is their proof of Proposition~8, extended to $c_f\geq0$. For $c_f\ne0$ the proposition shows that uniqueness can fail in either direction, with indeterminacy of the kind studied by Benhabib and Farmer \cite{BenhabibFarmer1994} when $c_f<0$. With admissibility defined through $(p,\nu)$, and with a stabilizing $P_\infty$ assumed explicitly, since $D\succeq0$ no longer forces $B$ to have full row rank, the statement and its proof extend to $D\succeq0$ when $(A_*,D^{1/2})$ is stabilizable, a sufficient condition, by the extension of Proposition~\ref{prop:md-graph}. The isotropy argument extends in the same way: a vector $(p,0)$ in $E^{\rm adm}$ then satisfies $D^{1/2}p=0$, these vectors form a $K_\rho$-invariant subspace, and an eigenvector in it would be a mode of $A_*$ with real part above $c_f/2\geq0$ that $D^{1/2}$ cannot reach, contrary to stabilizability; this covers the uncontrolled forcing states of ref.~\cite{AlvarezArgente2026}, for which $K_\rho$ has eigenvectors of the form $(p,0)$ and the condition on the mean path alone would not suffice.

\begin{proof}
We first show that equilibria correspond one-to-one to admissible solutions of $\dot Y=K_\rho Y$, a step that uses no condition on $D$, and that the admissible solutions are those in $E^{\rm adm}$. The second claim holds because a component along an eigenvalue with real part at or above $\rho/2$ makes $(p,\nu)$ a nonzero exponential polynomial with exponents to the right of $\rho/2$, which no component in $E^{\rm adm}$ can cancel. Given paths $(\nu,\mu)$ that are square-integrable under the discount, an agent's optimal costate is $y=P_\infty x+\varphi$, where the linear coefficient solves
\[
\dot\varphi=(\rho I-A_{\rm cl}^T)\varphi-QL\nu-P_\infty\bigl(F\nu+(C-BH)\mu\bigr),
\]
and since the eigenvalues of $\rho I-A_{\rm cl}^T$ have real parts above $\rho/2$, this equation has exactly one solution that is square-integrable under the discount, and individual optimality in the admissible control class selects it. Indeed, for that $\varphi$ the feedback $\alpha^\circ=-R^{-1}B^T(P_\infty x+\varphi)-H\mu$ is admissible, since the closed-loop matrix $A_{\rm cl}$ has eigenvalues with real parts below $\rho/2$ and the forcing is square-integrable under the discount. For any admissible control $\alpha$, It\^o's formula applied to $e^{-\rho t}(\tfrac12x^TP_\infty x+\varphi^Tx+\psi)$, where $\psi_t$ is the discounted integral from $t$ to $\infty$ of the remaining flow terms, completes the square: the cost of $\alpha$ on $[0,t]$ equals the value at time $0$, minus the expected discounted value at time $t$, plus $\tfrac12\E\int_0^te^{-\rho\tau}(\alpha-\alpha^\circ)^TR(\alpha-\alpha^\circ)\,d\tau$. The boundary term is bounded by a multiple of $e^{-\rho t}(\E|x_t|^2+|\varphi_t|^2)+e^{-\rho t}|\psi_t|$, whose first part is integrable and whose second part tends to zero, so it vanishes along a sequence of times, and $\alpha^\circ$ is the unique optimal admissible control. In an equilibrium the mean costate is therefore $p=P_\infty\nu+\varphi$, and by the reduction of Section~\ref{sec:md-si} the pair $(p,\nu)$ is an admissible solution; the map from equilibria to admissible solutions is injective, since $\mu=-(I_k+H)^{-1}R^{-1}B^Tp$ is determined by $p$. Conversely, fix a solution in $E^{\rm adm}$ and the mean action $\mu=-(I_k+H)^{-1}R^{-1}B^Tp$ that it implies. The process $p-P_\infty\nu$ solves the equation for $\varphi$, as the discounted Riccati equation for $P_\infty$ and the identity $D-BR^{-1}B^T=(C-BH)(I_k+H)^{-1}R^{-1}B^T$ show, and it is square-integrable under the discount, so it is the agents' $\varphi$. The same identity shows that $\xi=\E[x]-\nu$ solves $\dot\xi=A_{\rm cl}\xi$ with $\xi(0)=0$, so the agents' mean state is $\nu$, their mean action is $-R^{-1}B^Tp-H\mu=\mu$, and the paths form an equilibrium.

Let $E^s$ be the invariant subspace for the eigenvalues with real parts below $(\rho+c_f)/2$; by Proposition~\ref{prop:md-graph}, applied to $M_\rho$, it is the Lagrangian graph $p=\Pi\nu$, of dimension $n$. If $m_b=0$, no eigenvalue lies on or between the two lines, so $E^{\rm adm}=E^s$ and each initial mean determines exactly one solution. If $c_f<0$, then $E^{\rm adm}=E^s\oplus E^b$, where $E^b$ is the invariant subspace, of dimension $m_b$, for the eigenvalues between the two lines; $E^{\rm adm}$ projects onto the means because $E^s$ does, and the fiber over each initial mean is an affine space of dimension $\dim E^{\rm adm}-n=m_b$. If $c_f>0$, then $E^{\rm adm}\subset E^s$ with $\dim E^{\rm adm}=n-m_b$, and the projection is injective on $E^s$, hence on $E^{\rm adm}$, with an image of dimension $n-m_b$.
\end{proof}

In the scalar case the correspondence step, which needs only $\rho>0$ and a stabilizing $P_\infty$, reduces the count to the position of the roots of $\chi(z)=\det(zI-K_\rho)$ relative to $\rho/2$, and no hyperbolicity is needed. Since $\chi$ is a monic quadratic whose roots are symmetric about $(\rho+c_f)/2$, one root lies below $\rho/2$ and the other above it if and only if $\chi(\rho/2)<0$, that is,
\begin{equation}
\label{eq:S-determinacy}
d_*q_*+\Bigl(A-\frac\rho2\Bigr)\Bigl(A+c_f-\frac\rho2\Bigr)>0,
\end{equation}
whose left side equals $\Delta_\rho-c_f^2/4$; then, if $d_*\ne0$, the admissible root has an eigenvector with a nonzero mean component, which replaces Proposition~\ref{prop:md-graph}, and the equilibrium is unique for every initial mean. If $\chi(\rho/2)>0$ and $c_f<0$, both roots, real or complex with real part $(\rho+c_f)/2$, are admissible, and for each initial mean the equilibria form a one-parameter family: with $\rho=0.05$, $A=0.225$, $c_f=-0.4$, and $d_*q_*=0.01$, for example, the roots are $-0.075$ and $-0.275$, so that every initial mean marginal cost gives an equilibrium. If $\chi(\rho/2)\geq0$ and $c_f\geq0$, every root has real part at or above $\rho/2$, so no equilibrium exists for a nonzero initial mean. In the boundary case $\chi(\rho/2)=0$ with $c_f<0$, one root equals $\rho/2$ and is not admissible, while the other, $\rho/2+c_f$, is, so the equilibrium is again unique when $d_*\neq0$; condition~\eqref{eq:S-determinacy} is therefore sufficient but not necessary for uniqueness. For example, with $\rho=0.05$, $A=0.3$, $c_f=-0.2$, and $d_*q_*=-0.020625$, the roots are $0.025=\rho/2$ and $-0.175$. For $c_f=0$, condition~\eqref{eq:S-determinacy} is $\Delta_\rho>0$, the existence condition of the four regimes of Section~\ref{sec:S-discount}. The hypothesis $d_*\ne0$ matters: take $c_b=-B\ne0$, so that $d_*=0$ while a stabilizing $P_\infty$ exists; the mean then follows $\dot\nu=(A+c_f)\nu$ whatever the costate, and for $\rho=0.05$, $A=0.3$, $c_f=0.1$, and $q_*=0.5$, condition~\eqref{eq:S-determinacy} holds although the mean grows at the rate $0.4>\rho/2$, so no equilibrium exists for a nonzero initial mean.

\subsection*{Mixed state--action interactions}
In one dimension, the same count governs the mixed interactions of ref.~\cite{AlvarezArgente2026}, which our model sets to zero. Their general return contains $-X^T\Theta_{X\alpha}\alpha-x^T\Theta_{xA}\mA$, through which the mean state affects the marginal return to an agent's action and the mean action affects the marginal return to her state. With these terms, an own state--action cross term, and a symmetric $\Theta_A$ (part of their Assumption~AM.4), so that $\Gamma+\Theta_A$ is symmetric, the state--costate matrix for the mean marginal value and the mean state, as derived in ref.~\cite{QELQMFGExt}, has diagonal blocks whose sum, after transposition of the second, is $\rho I+(\Theta_{xA}-\Theta_{X\alpha})(\Gamma+\Theta_A)^{-1}B^T$. In the canonical test~\eqref{eq:md-canonical-test} this mismatch takes the place of $F^T$, so the effective drift spillover is $B(\Gamma+\Theta_A)^{-1}(\Theta_{xA}-\Theta_{X\alpha})^T$. In several dimensions it is generally not a multiple of the identity, and the effective state weight generally loses its symmetry as well, so that neither Proposition~\ref{prop:md-graph} nor Proposition~\ref{prop:S-admissible} applies; their restriction $\Theta_{X\alpha}=\Theta_{xA}$ (their Section~9) removes both defects and is therefore the remaining part of reciprocity. In one dimension every real $2\times2$ matrix satisfies $K^T\J+\J K=(\tr K)\J$, so the flow remains conformally symplectic, with center $(\rho+c_{\rm mix})/2$, where in our notation $c_{\rm mix}=B(\theta_{xA}-\theta_{X\alpha})/(R+\theta_A)$ for scalar mixed interactions $\theta_{X\alpha}$ and $\theta_{xA}$. The correspondence step of the proof carries over, since the mixed terms only add forcing to the agent's linear coefficient, so if $B\ne0$ the argument behind~\eqref{eq:S-determinacy} applies with $c_{\rm mix}$ in place of $c_f$: without the restriction, the equilibrium is indeterminate if $c_{\rm mix}<0$ and fails to exist for a nonzero initial mean if $c_{\rm mix}>0$ whenever $\chi(\rho/2)>0$, that is, whenever the roots are complex or are real and within $|c_{\rm mix}|/2$ of the center, as ref.~\cite{QELQMFGExt} shows with a one-state example. In the open-economy example of ref.~\cite{AlvarezArgente2026}, world capital lowers the marginal utility cost of investing while world investment leaves the return to capital unchanged, so that $\theta_{X\alpha}<0=\theta_{xA}$, which moves the center to the right, toward nonexistence \cite{QELQMFGExt}.

\section{Supplements to Sections 2--4 of the main text}
\label{sec:S-field}

\subsection*{Riemannian and nonlocal extensions}
The adjoint relation between the linearized value operator and the FPK equation uses two facts, that integration by parts transfers the transport derivative and that the diffusion operator is self-adjoint, and both extend beyond Euclidean space. On a Riemannian manifold $(\cM,\textup{g})$, the same argument uses $\mathrm{div}_\textup{g}$ and the Laplace--Beltrami operator $\Delta_\textup{g}$, and curvature enters only the viscous energy balance below \cite{Villani2009}. The duality also holds for nonlocal diffusion generated by a self-adjoint Dirichlet form, such as fractional powers of the Laplacian.

\subsection*{The viscous energy balance}
Viscosity does not affect the momentum balance of the main text, since self-adjointness cancels the two diffusion terms, but it introduces a source to the energy balance: for an uncoupled problem, in which $H$ does not depend on $m$, with $H=\tfrac12|\grad u|^2+V(x)$, where under the Legendre--Fenchel convention of the main text $V=-\ell$ for a running cost $\tfrac12|\alpha|^2+\ell(x)$, the flat Bochner identity gives
\begin{equation}
\label{eq:S-energy-balance}
\frac{d}{dt}\int m\,H\,dx=\varepsilon\int m\,\bigl(|D^2u|^2+\Lap V\bigr)\,dx.
\end{equation}
The source is nonnegative when $\Lap V\ge0$, that is, when the running state cost $\ell$ is superharmonic. On a curved state space the same calculation adds the Bochner--Weitzenb\"ock term $\varepsilon\int m\,\Ric(\nabla_\textup{g}u,\nabla_\textup{g}u)$, so a lower Ricci bound controls the curvature contribution, which enters only through viscosity. The density-weighted squared norm of the Hessian in \eqref{eq:S-energy-balance} is, up to the factor $2\varepsilon$, the expected squared norm of the integrand $Z_t=\sqrt{2\varepsilon}\,D^2u(t,X_t)$ of the backward stochastic differential equation of the main text, so the stochastic costate and the energy balance depend on the same second derivative.

\subsection*{A multi-symplectic box scheme}
The inviscid MFG has Lagrangian density $\mathscr L=-m\,\dt u+m\,H(x,\grad u)$, whose polymomenta are $\pi^t=\partial\mathscr L/\partial(\dt u)=-m$ and $\boldsymbol\pi=\partial\mathscr L/\partial(\grad u)=m\,D_pH$. Since the first relation cannot be solved for $\dt u$, the density is the momentum conjugate to the value and the covariant Legendre transform is degenerate; the relation $\pi^t+m=0$ is a primary constraint in Dirac's sense \cite{Dirac1950}, so the MFG belongs to the degenerate class of multi-symplectic systems, with presymplectic forms $\omega=-dm\wedge du$ and $\boldsymbol\kappa=d\boldsymbol\pi\wedge du$. To respect the degeneracy, we use a staggered Preissmann box scheme, with values $u_i^n$ on the space-time nodes and densities $m_{i+1/2}^{n+1/2}$ at the cell centers. Midpoint differences define the discrete action $\mathcal S_d=\sum_{n,i}\Delta t\,\Delta x\,(-m\,\delta_tu+m\,H(x,\delta_xu))$, from which the discrete counterpart of the endpoint term of the action is subtracted. Varying $m$ gives a local discrete Hamilton--Jacobi equation, and varying $u$ over the four adjacent cells gives a discrete FPK equation whose stencil is the exact discrete transpose of the linearized HJB stencil; the negative sign in the flux block comes from discrete integration by parts. A discrete $d^2=0$ argument gives the discrete multi-symplectic form formula, and the construction is well-defined exactly when the partitioned Runge--Kutta methods are symplectic in both space and time \cite{TranLeok2022}. Thus, the variational construction supplies multi-symplecticity, while well-definedness requires symplecticity.

\subsection*{Learned solvers and diffusion models}
Deep learning solvers for heterogeneous-agent master equations \cite{GuLauriereMerkelPayne2024} train a network on $0=-\rho V+\mathcal R+(\mathcal L_x+\mathcal L_z+\mathcal L_g)V$, with flow payoff $\mathcal R$, whose coupling term $\mathcal L_gV=\int(\delta V/\delta g)\,\mu_g$ pairs the measure derivative with the Kolmogorov drift. The LQ game, whose mixed state--measure derivative is explicit \eqref{eq:S-mean-derivative}, supplies an exact benchmark for such solvers. Their finite-agent, discrete-state, and projection reductions can each be read as an adjoint discretization of the HJB/FPK pair; for the projection method, the left (Koopman) eigenfunctions of the non-self-adjoint forward operator supply test functions that preserve the pairing, which gives a Petrov--Galerkin method.

Score-based diffusion models \cite{SongEtAl2021,Anderson1982} can be read in the same way. The score plays the role of a costate, the Schr\"odinger bridge \cite{Leonard2014} factors its density into forward and backward factors with a conserved pairing, and for a discrete kernel an ideal learned score can be read as implementing the cotangent lift of the noising scheme under a marginal-weighted pairing.

\bibliographystyle{amsplain}
\bibliography{references}

\end{document}